\documentclass{article}
\usepackage{graphicx} 

\usepackage{geometry}
\usepackage[round]{natbib}
\usepackage{booktabs}
\usepackage{amsmath,amssymb,amsthm}
\usepackage{dsfont}
\usepackage[ruled,noend,linesnumbered]{algorithm2e}
\usepackage{xurl}
\usepackage{xcolor}
\usepackage{listings}
\definecolor{vsKeyword}{HTML}{AF00DB}   
\definecolor{vsConstant}{HTML}{0000FF}  
\definecolor{vsType}{HTML}{267F99}      
\definecolor{vsFunction}{HTML}{795E26}  
\definecolor{vsVariable}{HTML}{001080}  
\definecolor{vsString}{HTML}{A31515}
\definecolor{vsComment}{HTML}{008000}
\definecolor{vsNumber}{HTML}{098658}
\newif\iflstvsnumber
\newcommand{\lstvsname}[1]{\global\lstvsnumberfalse\color{#1}}
\newcommand{\lstvsdot}{\iflstvsnumber{\color{vsNumber}.}\else.\fi}
\lstdefinestyle{vscode}{
  language=Python,
  columns=fixed, basewidth=0.525em,  
  alsoletter={0123456789},
  keywords={from, import, as, for, in},
  keywordstyle=\lstvsname{vsKeyword},
  keywords=[2]{None, True},
  keywordstyle=[2]\lstvsname{vsConstant},
  keywords=[3]{fast_sddp, matplotlib, pyplot, plt, AutoregressiveModel, DecisionProblem, DynamicOptimizer, NormalDist},
  keywordstyle=[3]\lstvsname{vsType},
  keywords=[4]{rand, range, add_variable, solve, simulate, subplots, plot_convergence, plot_stage_objective},
  keywordstyle=[4]\lstvsname{vsFunction},
  keywords=[5]{0, 1, 2, 4, 9, 01, 02, 10, 12, 20, 100, 10000},
  keywordstyle=[5]{\global\lstvsnumbertrue\color{vsNumber}},
  identifierstyle=\lstvsname{vsVariable},
  stringstyle=\color{vsString},
  commentstyle=\color{vsComment},
  literate=*{.}{{\lstvsdot}}1,
}
\usepackage[hidelinks]{hyperref}

\newcommand{\fsddp}{\texttt{fast\_sddp}}

\newcommand{\Ed}{\mathds{E}}
\newcommand{\Pd}{\mathds{P}}
\newcommand{\Rd}{\mathds{R}}
\newcommand{\xib}{\boldsymbol{\xi}}
\newcommand{\Fc}{\mathcal{F}}
\newcommand{\Vc}{\mathcal{V}}
\newcommand{\Xc}{\mathcal{X}}
\newcommand{\Yc}{\mathcal{Y}}

\newtheorem{lemma}{Lemma}
\newtheorem{proposition}{Proposition}

\title{fast\_sddp: A Fast and Reliable Open-Source SDDP Library for Markovian Stochastic Programs}
\author{David Wozabal}
\date{\today}

\begin{document}

\maketitle
\begin{abstract}
	Stochastic dual dynamic programming (SDDP) is the method of choice for multi-stage stochastic programs with many stages, but realistically sized problems often require long runtimes for convergence. In this paper, we present \fsddp{}, an open-source SDDP library for linear problems with Markovian uncertainty represented by scenario lattices. Its core is written in C++ and uses the free LP solver Clp, and a modeling language in Python hides the complexities of decomposition from the user. The library is designed for speed and a small memory footprint, and it is numerically robust. Furthermore, we propose a framework that guarantees valid statistical convergence certificates, even when testing for convergence several times, and a control variate that reduces the variance of the estimated policy value by several orders of magnitude. In a comparison with SDDP.jl, MSPPy, and StOpt on eight test problems, \fsddp{} is the fastest library in every case and requires a fraction of the memory of SDDP.jl and MSPPy. To reach a bound within $0.1$\% of the converged value, SDDP.jl needs $7.0$ to $96.5$ times as long, StOpt requires $9.6$ to $49.1$ times as long, and serial MSPPy needs $4.5$ to $9.7$ times as long as \fsddp{} on a single thread. On a well-known hydro planning problem with $120$ stages, \fsddp{} certifies an optimality gap of $1$\% within about three hours, which, to the best of our knowledge, has not been achieved before.
\end{abstract}

\section{Introduction}
Multi-stage stochastic programming problems with many stages are notoriously hard \citep{Shapiro2006}. In the last decades, Stochastic dual dynamic programming (SDDP), originally proposed by \citet{PereiraPinto1985,PereiraPinto1991} for hydro planning, has proven to be one of the most successful methods to tackle stochastic programming problems with many decision stages and stagewise independent or Markovian randomness. We refer to \citet{FullnerRebennack2025} for a recent comprehensive review of the SDDP related literature.

The main advantage of SDDP over competing methods is that its effort grows only polynomially with the number of stages \citep{Lan2022}. Despite this ability to handle multi-stage problems efficiently, SDDP is computationally demanding because realistic problems require thousands of iterations and often entail solving millions of nodal problems. In this paper, we present \fsddp{}, an open-source library that focuses on the problem class most relevant in applications, i.e., linear problems with Markovian uncertainty represented by scenario lattices, and is designed to solve these problems quickly, reliably, and reproducibly. 

The contribution of the paper is fourfold:
\begin{enumerate}
	\item We present the design of \fsddp{}, whose core is written in C++ and uses the open-source LP solver Clp \citep{ForrestClp}. To facilitate fast solution of large problems, the stage problems remain in memory, every solve starts from the stored basis of its node, and the backward pass is parallelized over the nodes of a stage. Furthermore, we ensure that the solver is numerically robust and produces bit-identical results for any number of threads. The library is developed with the substantial involvement of Claude Code and verified through a large number of automated tests and comparisons with other libraries.

    \item We discuss the effect of repeated convergence tests in SDDP and argue that if every test uses new independent paths, any policy eventually passes a test almost surely. We avoid this problem by fixing the test paths. Furthermore, we propose an alternative unbiased estimate of the policy value that reduces the variance by factors of $69$ to $264$ on larger problems and by more than three orders of magnitude on smaller cases. Combined, these measures yield statistically sound convergence checks that trigger earlier and require fewer test paths, reducing the computational effort.

	\item We compare \fsddp{} with SDDP.jl, MSPPy, and StOpt \citep{DowsonKapelevich2021,DingAhmedShapiro2019,GevretEtAl2018} on eight test problems from energy, finance, and operations management. \fsddp{} is the fastest library in every case: SDDP.jl needs $7.0$ to $96.5$ times as long to reach a bound within $0.1$\% of the final bound, and StOpt, which uses the same LP solver as \fsddp{}, $9.6$ to $49.1$ times. On a well-known problem of optimizing the Brazilian power system with $120$ stages, \fsddp{} attains a tighter bound after $5$ minutes than any other library achieves after $20$ minutes. Within about three hours, \fsddp{} certifies a gap of $1$\% for this problem, which, to the best of our knowledge, has not been achieved before. Moreover, \fsddp{} requires considerably less memory than SDDP.jl and MSPPy.

	\item We provide a modeling language in Python that completely conceals the decomposition from the user and offers easy interfaces for the modeler to specify standard stochastic processes, construct scenario lattices, perform out-of-sample evaluations of trained policies, and compare against common stochastic programming benchmarks such as model predictive control or clairvoyant bounds. We make \fsddp{} available as open-source software, which can be installed with \texttt{pip} on Linux, macOS, and Windows and requires no commercial solver licenses. The documentation contains all test problems of this paper with formulations and code.
\end{enumerate}

The remainder of the paper is structured as follows: Section~\ref{sec:background} introduces the problem and reviews the literature. Section~\ref{sec:design} describes the design and implementation of \fsddp{}, and Section~\ref{sec:benchmarks} reports the results of the comparisons with other libraries on the benchmark problems. Section~\ref{sec:conclusion} concludes the paper.

\textbf{Notation}: We define all random quantities on a common probability space $\Yc=\left(\Omega,\Fc, \Pd \right)$. All equations and inequalities involving random quantities are meant to hold almost surely (a.s.) unless otherwise stated. The measurability of a random variable $X$ with respect to a sigma-algebra $\mathcal{G}$ is denoted by $X \triangleleft \mathcal{G}$. For an integer $N$, we write $[N] = \{1, \ldots, N\}$.

\section{Background and Literature} \label{sec:background}
In this section, we revisit the classic SDDP algorithm in Section~\ref{sec:setup}, discuss the state of the art in Section~\ref{sec:variants}, and survey existing implementations in Section~\ref{sec:software}. For a comprehensive recent review of the methodology and applications of SDDP, we refer to \citet{FullnerRebennack2025}.

\subsection{The Setup and a Sketch of Classic SDDP} \label{sec:setup}
Let $\xib = (\xib_1, \ldots, \xib_T)$ be a discrete time stochastic process with $\xib_t: \Omega \to \Rd^{N_t}$, where the starting state $\xi_1$ is deterministic. We write $\xib^t = (\xib_1, \ldots, \xib_t)$ for the history of the process up to stage $t$ and define the filtration $\Fc_t = \sigma(\xib^t)\subseteq \Fc$. Analogously, $x^t = (x_0, x_1, \ldots, x_t)$ denotes the history of decisions. We consider the finite horizon multi-stage stochastic programming problem
\begin{equation} \label{eq:msp}
	V_1(x_0, \xi_1) = \left\{
	\begin{array}{lll}
		\underset{x_1,x_2,\ldots,x_{T}}{\max} & \multicolumn{1}{l}{\Ed \left[ \sum_{t=1}^T \Pi_t(x_t, \xib^t) \right]} \\
		\text{s.t.} & x_t \in \Xc_t(x^{t-1}, \xib^t), & t \in [T], \\
		& x_t \triangleleft \Fc_t, & t \in [T],
	\end{array}
	\right.
\end{equation}
where $\Pi_t(x_t, \xib^t)$ is the profit in stage $t$ and $\Xc_t(x^{t-1}, \xib^t) \subseteq \Rd^{M_t}$ is the set of feasible decisions. The decisions $x_t: \Omega \to \Rd^{M_t}$ are random variables, and the nonanticipativity constraint $x_t \triangleleft \Fc_t$ ensures that they depend only on the history $\xib^t$ and not on future realizations of the process. The parameter $x_0$ together with $\xi_1$ constitutes the known initial state. It is well known that problem \eqref{eq:msp} is $\#$P-hard already for $T = 2$ as the dimension of the randomness grows \citep{HanasusantoKuhnWiesemann2016}. While this is not an issue for practical problems with a moderate number of random variables, the computational difficulties are greatly exacerbated for $T \gg 2$ \citep{Shapiro2006}. 

SDDP traditionally addresses the curse of dimensionality in the number of stages by assuming that the randomness is stagewise independent and finitely supported, i.e., $\xib_{t+1}$ is independent of $\xib^t$ for all $t$, and $\xib_t$ takes values in $\{\xi_{t,1}, \ldots, \xi_{t,J_t}\}$ with probabilities $p_{tj} = \Pd(\xib_t = \xi_{tj})$. In this case, profits and feasible sets can be written as functions of $\xib_t$ instead of $\xib^t$. Furthermore, we assume that the decisions $x_t$ are defined such that the feasible sets $\Xc_t$ depend only on $x_{t-1}$ instead of the whole history $x^{t-1}$. Finally, classic SDDP assumes that the stage problems are linear, i.e.,
\begin{equation} \label{eq:linear}
	\Pi_t(x_t, \xi_t) = c_t(\xi_t)^\top x_t, \qquad \Xc_t(x_{t-1}, \xi_t) = \left\{ x_t \in \Rd^{M_t}_+ : A_t(\xi_t)\, x_t = b_t(\xi_t) - B_t(\xi_t)\, x_{t-1} \right\}.
\end{equation}

Under these assumptions, we can express the value functions associated with the dynamic programming formulation of \eqref{eq:msp} as
\begin{equation} \label{eq:dynamic_programming}
	V_t(x_{t-1}, \xi_t) = \left\{
	\begin{array}{ll}
		\underset{x_t \in \Rd^{M_t}}{\max} & \Pi_t(x_t, \xi_t) + \Ed \left[ V_{t+1}(x_t, \xib_{t+1}) \right] \\
		\text{s.t.} & x_t \in \Xc_t(x_{t-1}, \xi_t)
	\end{array}
	\right., \quad \forall t \in [T].
\end{equation}
Note that, due to stagewise independence, the expectation in the above expression is unconditional. 

It is convenient to define the so-called \emph{post-decision} value functions \citep[see][]{Powell2011} as $\Vc_{T}\equiv 0$ and
\begin{equation} \label{eq:post_decision}
	\Vc_t(x_t) = \Ed\left[ V_{t+1}(x_t, \xib_{t+1}) \right] = \sum_{j \in [J_{t+1}]} p_{t+1,j} V_{t+1}(x_t, \xi_{t+1,j}), \quad \forall t \in [T-1].
\end{equation}
Since the optimal value of a linear maximization problem is concave in its right-hand side, backward induction shows that $V_t(\cdot, \xi_t)$ and $\Vc_t$ are concave and piecewise linear, provided the stage problems are feasible and bounded. Note that the state at the beginning of stage $t$ consists of an \emph{environmental state} $\xi_{t}$ and a \emph{resource state} $x_{t-1}$ \citep[e.g.,][]{LohndorfWozabalMinner2013}. While the dynamic programming literature often distinguishes between the decisions (actions) in stage $t-1$ and the resource state at the beginning of stage $t$, we identify the two for ease of notation.

The main idea of SDDP is to approximate the concave functions $\Vc_t$ from above by the minimum of finitely many affine functions, called \emph{cuts}, defined by the intercepts $\alpha_{tl}$ and slopes $\beta_{tl}$
\begin{equation} \label{eq:cuts}
	\overline{\Vc}_t^k(x_t) = \min_{l \in [L_t^k]} \left\{ \alpha_{tl} + \beta_{tl}^\top x_t \right\} \geq \Vc_t(x_t),
\end{equation}
where $k$ is the iteration of the SDDP algorithm, $L_t^k$ is the number of cuts in stage $t$, and cuts are added iteratively. Replacing $\Vc_t$ by $\overline{\Vc}_t^k$ in \eqref{eq:dynamic_programming} yields approximate value functions $\overline{V}_t^k$ which can be represented by the following linear program
\begin{equation} \label{eq:stage_lp}
	\overline{V}_t^k(x_{t-1}, \xi_t) = \left\{
	\begin{array}{lll}
		\underset{x_t, \theta}{\max} & c_t(\xi_t)^\top x_t + \theta \\
		\text{s.t.} & A_t(\xi_t)\, x_t = b_t(\xi_t) - B_t(\xi_t)\, x_{t-1}, & x_t \geq 0, \\
		& \theta \leq \alpha_{tl} + \beta_{tl}^\top x_t, & l \in [L_t^k],
	\end{array}
	\right.
\end{equation}
where the variable $\theta$ is fixed at zero if there are no cuts, i.e., if $L_t^k = 0$. The last stage never receives cuts, so $\overline{\Vc}_T^k \equiv \Vc_T \equiv 0$. Since $\overline{V}_t^k(\cdot, \xi_t)$ is concave, a supergradient at $x_{t-1}$ is given by $g_t(\xi_t, x_t) = -B_t(\xi_t)^\top \pi$, where $\pi$ is an optimal dual solution for the equality constraints \citep[e.g.,][]{ShapiroDentchevaRuszczynski2021}.

Each iteration $k$ of SDDP consists of two passes. The \emph{forward pass} samples a path $\hat\xi_2^k, \ldots, \hat\xi_T^k$ and solves \eqref{eq:stage_lp} stage by stage along the path, starting from $\hat x_0^k = x_0$ and passing the optimal solution $\hat x_t^k$ on as the incoming resource state of stage $t+1$. This simulates the policy defined by the current approximations and yields the \emph{trial points} $\hat x_t^k$. The profit $\sum_{t=1}^T c_t(\hat\xi_t^k)^\top \hat x_t^k$ is an unbiased estimate of the expected profit of this policy. The \emph{backward pass} improves the approximations at the trial points. Going backwards from $t = T$ to $t = 2$, it evaluates $\overline{V}_t^{k+1}(\hat x_{t-1}^k, \xi_{tj})$ for every realization $j \in [J_t]$ with the already updated approximation $\overline{\Vc}_t^{k+1}$, which contains at least one cut. With optimal values $v_{tj}^k$ and supergradients $g_{tj}^k$, concavity and $V_t \leq \overline{V}_t^{k+1}$ imply that
\begin{equation} \label{eq:new_cut}
	\Vc_{t-1}(x) \leq \sum_{j \in [J_t]} p_{tj} \left( v_{tj}^k + (g_{tj}^k)^\top (x - \hat x_{t-1}^k) \right) = \underbrace{\sum_{j \in [J_t]} p_{tj} \left( v_{tj}^k - (g_{tj}^k)^\top \hat x_{t-1}^k \right)}_{a_{tk}} + \underbrace{\Bigl( \sum_{j \in [J_t]} p_{tj} g_{tj}^k \Bigr)^\top}_{b_{tk}} x, \quad \forall x,
\end{equation}
which is added as a new cut to $\overline{\Vc}_{t-1}^{k+1}$. Algorithm~\ref{alg:sddp} summarizes the resulting method.

\begin{algorithm}[t]
	\caption{SDDP for stagewise independent processes with finite support}
	\label{alg:sddp}
	\KwIn{initial state $(x_0, \xi_1)$, realizations $\xi_{tj}$ with probabilities $p_{tj}$ for $t = 2, \ldots, T$ and $j \in [J_t]$}
	\KwOut{approximations $\overline{\Vc}_t^k$, upper bound $\bar z^k$, profits $\underline{z}^k$ of the forward passes}
	$k \gets 0$, \ $L_t^0 \gets 0$ for $t \in [T]$\;
	\While{stopping criterion not met}{
		\tcp{forward pass}
		sample $\hat\xi_t^k$ from $\{\xi_{t,1}, \ldots, \xi_{t,J_t}\}$ for $t = 2, \ldots, T$\;
		set $\hat\xi_1^k \gets \xi_1$ and $\hat x_0^k \gets x_0$\;
		\For{$t = 1, \ldots, T$}{
			$\hat x_t^k \gets$ optimal solution of \eqref{eq:stage_lp} for $\overline{V}_t^k(\hat x_{t-1}^k, \hat\xi_t^k)$\;
		}
		$\underline{z}^k \gets \sum_{t=1}^T c_t(\hat\xi_t^k)^\top \hat x_t^k$\;
		\tcp{backward pass}
		\For{$t = T, \ldots, 2$}{
			\For{$j \in [J_t]$}{
				$(v_{tj}^k, g_{tj}^k) \gets$ value and supergradient of $\overline{V}_t^{k+1}(\cdot, \xi_{tj})$ at $\hat x_{t-1}^k$\;
			}
			$\overline{\Vc}_{t-1}^{k+1} \gets \overline{\Vc}_{t-1}^{k}$ extended by the cut \eqref{eq:new_cut}\;
		}
		$\bar z^{k+1} \gets \overline{V}_1^{k+1}(x_0, \xi_1)$, \ $k \gets k + 1$\;
	}
\end{algorithm}

Under these assumptions, there is a single post-decision value function per stage. Every cut is valid for all realizations, so the $J_t$ subproblems associated to the scenarios of a stage share their cuts, and the number of cuts increases with the number of iterations. Furthermore, an iteration requires $T$ LP solves in the forward pass and $\sum_{t=2}^{T} J_t$ in the backward pass, i.e., the effort per iteration is linear in the number of stages.

SDDP provides bounds on the optimal value in every iteration. Since the cuts overestimate the value functions, $\bar z^k = \overline{V}_1^k(x_0, \xi_1)$ is an optimistic bound for $k \geq 1$, i.e., $\bar z^k \geq V_1(x_0, \xi_1)$, which is nonincreasing in $k$ since cuts are only added. Conversely, the $\overline{V}_t^k(x_{t-1}, \xi_t)$ define a feasible and, therefore, suboptimal policy that can be simulated on independent sample paths, yielding a statistical bound on $V_1(x_0, \xi_1)$. In the linear case, SDDP converges after finitely many iterations with probability one \citep{PhilpottGuan2008,Shapiro2011}.

\subsection{Variants and State of the Art} \label{sec:variants}
Since its introduction, SDDP has been analyzed and extended in many directions. We classify the literature into three groups. The first group studies the theoretical properties of SDDP, namely its convergence, complexity, bounds, and stopping criteria. The second group extends the class of problems that SDDP can solve, particularly regarding the modeling of uncertainty, risk aversion, infinite planning horizons, and integer variables. The third group improves computational performance through cut selection as well as regularization, parallelization, and batch learning.

\subsubsection{Convergence and Complexity} \label{sec:convergence}
The first convergence results concern linear problems with stagewise independent and finitely supported randomness in the right-hand sides. \citet{ChenPowell1999} propose CUPPS, a variant of SDDP, and prove its convergence with probability one. \citet{PhilpottGuan2008} give a simpler proof based on the finiteness of the set of distinct cuts, which establishes convergence in finitely many iterations with probability one and does not rely on an independence assumption that is implicit in the earlier proofs. \citet{GirardeauLeclerePhilpott2015} extend the analysis to convex, possibly nonlinear stage problems, for which convergence is in general only asymptotic, and \citet{Guigues2016} proves convergence of risk-averse variants for convex problems.

A second line of research is concerned with complexity. While the number of scenarios that a sample average approximation requires for a given accuracy grows exponentially with the number of stages, \citet{Lan2022} shows that the iteration complexity of deterministic variants of SDDP grows only mildly with the number of stages and linearly for discounted problems. \citet{ZhangSun2022} derive upper and lower bounds on the number of iterations of SDDP-type algorithms, which are polynomial in the number of stages but exponential in the dimension of the resource state. SDDP is therefore well suited for problems with many stages and relatively low-dimensional resource states.

\subsubsection{Bounds and Stopping Criteria} \label{sec:bounds}
While the optimistic bound $\bar z^k$ requires only the solution of the first-stage problem, the pessimistic bound is a statistical estimate that is expensive to compute with high precision, making the choice of a stopping criterion delicate. \citet{Shapiro2011} points out that the classic criterion of \citet{PereiraPinto1991} provides no guarantee on the accuracy of the solution, as the variance of the simulated profits may lead to erroneous early termination, and instead suggests stopping when the difference between the optimistic bound and the confidence bound of the policy value falls below a tolerance. \citet{HomemDeMelloDeMatosFinardi2011} formulate stopping rules as statistical hypothesis tests.

Other work computes deterministic pessimistic bounds. \citet{PhilpottDeMatosFinardi2013} use inner approximations of the value functions, which is particularly useful for risk-averse problems. \citet{LeclereEtAl2020} derive a dual version of SDDP from Fenchel duality that yields converging deterministic bounds.

\subsubsection{Modeling Uncertainty} \label{sec:uncertainty}
Classic SDDP requires a stagewise independent process with finite support, an assumption that is often violated in applications. If the true distribution is continuous and stagewise independent, a finitely supported approximation is typically obtained by sampling. \citet{Shapiro2011} analyzes the statistical properties of this sample average approximation.

The most common approach to interstage dependence is state augmentation: If the randomness enters only the right-hand sides and follows a linear time series model, past realizations can be added to the resource state without destroying concavity, and \citet{InfangerMorton1996} show how cuts can then be shared between scenarios. However, it increases the dimension of the resource state and cannot handle dependent randomness in the objective or the constraint matrix, such as prices in trading problems.

Alternatively, the process can be modeled as a Markov process and approximated by a Markov chain with $J_t$ states per stage, a so-called \emph{scenario lattice}. The post-decision value functions then depend on the current state $\xi_{ti}$ of the chain, i.e.,
\begin{equation} \label{eq:markov_post_decision}
	\Vc_t(x_t, \xi_{ti}) = \sum_{j \in [J_{t+1}]} p_{t+1,ij} V_{t+1}(x_t, \xi_{t+1,j}), \qquad p_{t+1,ij} = \Pd\left(\xib_{t+1} = \xi_{t+1,j} \mid \xib_t = \xi_{ti}\right), \quad t \in [T-1],
\end{equation}
and SDDP maintains one cut approximation per state, where the probabilities $p_{tj}$ in \eqref{eq:new_cut} are replaced by the transition probabilities. Every node of the lattice thus has its own instance of the stage problem \eqref{eq:stage_lp}, which we call its \emph{nodal problem}.

\citet{MoGjelsvikGrundt2001} combine stochastic dynamic programming over the states of a Markov chain for electricity prices with SDDP over reservoir levels, and \citet{PhilpottDeMatos2012} model inflows in the New Zealand system by a Markov chain of wet and dry states with a separate set of cuts for each state. \citet{LohndorfWozabalMinner2013} use a lattice for the exogenous state that drives electricity prices to optimize the operation of hydro storage, and \citet{LohndorfWozabal2021} use lattices of multi-factor price processes to value gas storage. 

Lattices are typically constructed through optimal quantization, which originates from quantization trees for optimal stopping problems \citep{BallyPages2003} and is combined with SDDP by \citet{BonnansCenChristel2012} for the management of energy contracts. \citet{Lohndorf2016} compares scenario generation methods, including optimal quantization, empirically, and \citet{KiszkaWozabal2022} show that the optimal value of linear Markovian problems is Lipschitz continuous with respect to a distance between Markov processes, which bounds the error of lattice approximations. 

Since the bounds of SDDP are only valid for the discrete approximation, the resulting policies should be evaluated out of sample on the true process. For lattices, this is usually done by mapping each realization to the nearest state of the chain in the respective stage and using the value function of this state \citep{BonnansCenChristel2012,LohndorfShapiro2019}, which \citet{TercaWozabal2021} refer to as rounding to a lattice node. They show that, under mild regularity conditions, the value functions and decisions of the rounded problems converge to those of the continuous problem as the lattice is refined.

\subsubsection{Risk Aversion} \label{sec:risk}
Risk aversion is typically incorporated into SDDP by nested risk measures, which are time consistent and preserve the structure of the dynamic programming equations \eqref{eq:dynamic_programming}. In particular, \citet{Shapiro2011} replaces the expectation in \eqref{eq:dynamic_programming} with a convex combination of the expectation and the conditional value at risk (CVaR). For this formulation, the cuts \eqref{eq:new_cut} remain valid if the probabilities $p_{tj}$ are replaced by risk-adjusted weights that assign more weight to realizations with low values $v_{tj}$. \citet{PhilpottDeMatos2012} combine this approach with a Markov chain model of inflows and study the effect of risk aversion on the policies for the New Zealand system. Since the value of a policy under a nested risk measure cannot be estimated by averaging simulated profits, \citet{KozmikMorton2015} propose an importance sampling scheme for its estimation, while \citet{PhilpottDeMatosFinardi2013} compute deterministic bounds.

\subsubsection{Infinite Horizons and Integer Variables} \label{sec:extensions}
Some problems, such as the long-term operation of reservoirs, are naturally modeled with an infinite horizon. \citet{ShapiroDing2020} consider discounted infinite horizon problems whose data repeat periodically and solve them by a variant of SDDP in which the value functions of stages at the same position in different periods coincide, so that only one cut approximation per position is needed. \citet{Dowson2020} generalizes the sequence of stages to a policy graph, which can represent Markov chains as well as cycles that model infinite horizon problems. 

Another set of problems that cannot be solved with classic SDDP are those that involve binary or integer decisions, for example, unit commitment decisions or lumpy investments. The resulting non-convexity of the nodal problems destroys the concavity of the value functions, so that cuts derived from the linear relaxation are valid but generally not tight. \citet{ZouAhmedSun2019} show that Lagrangian cuts are tight if the resource states are binary, which yields SDDiP, a finitely convergent algorithm. \citet{PhilpottWahidBonnans2020} approximate monotone nonconvex value functions by step functions, \citet{AhmedCabralDaCosta2022} use nonlinear cuts based on the Lipschitz continuity of the value functions, and \citet{ZhangSun2022} introduce generalized conjugacy cuts that guarantee global convergence for several classes of mixed-integer nonlinear problems.

\subsubsection{Cut Selection} \label{sec:cut_selection}
Every SDDP iteration adds cuts to the value function approximation, so the nodal problems \eqref{eq:stage_lp} grow over time, although many cuts are dominated by others and do not affect the approximation at relevant states. Cut selection removes such cuts to keep the nodal problems small. \citet{PfeifferApparigliatoAuchapt2012} propose an exact test that solves a linear program to check whether a cut is dominated by the other cuts everywhere, as well as a heuristic that retains only cuts defining the approximation at one or more previously visited trial points. \Citet{DeMatosPhilpottFinardi2015} propose the closely related Level~1 dominance criterion and report substantial reductions of computation times. Instead of removing cuts, \citet{LohndorfWozabalMinner2013} add a new cut only if it improves the current approximation by more than a threshold $\varepsilon$.

\subsubsection{Regularization, Parallelization, and Batch Learning} \label{sec:acceleration}
A final group of contributions accelerates SDDP by either reducing the number of iterations or decreasing the wall-clock time per iteration.

Regularization keeps the trial points of the forward pass close to previous trial points or a stability center, similar to bundle methods, which avoids erratic trial points in early iterations. \citet{AsamovPowell2018} add a quadratic penalty around the previous trial points to the forward pass problems. \citet{GuiguesLejeuneTekaya2020} prove convergence of a regularized SDDP for convex nonlinear problems, and \citet{VanAckooijDeOliveiraSong2019} choose trial points as normal solutions of level-constrained stage problems, which combines ideas of level bundle methods with nested decomposition and SDDP.

Since the subproblems of different scenarios in the forward pass and different realizations in the backward pass are independent, SDDP lends itself to parallelization. \citet{PintoBorgesMaceira2013} distribute the subproblems of each stage over processors with dynamic load balancing and optimized communication of cuts. \citet{AvilaPapavasiliouLohndorf2022} compare synchronous and asynchronous versions of schemes that parallelize over sampled scenarios and over the nodes of the stochastic process, and find that parallelization over nodes scales well with shared memory, while asynchronous computation does not help to reach tight optimality gaps.

Finally, \citet{AvilaPapavasiliouLohndorf2024} adapt experience replay from reinforcement learning to SDDP. Every few iterations, they compute cuts at a batch of trial points stored in earlier iterations.

\subsection{Existing Implementations} \label{sec:software}
SDDP is implemented in a number of commercial and open-source software packages. Several commercial or proprietary tools for hydrothermal planning are in industrial use, for example PSR's SDDP \citep{PSRSDDP}, NEWAVE and DECOMP in Brazil \citep{MaceiraEtAl2018}, ProdRisk in the Nordic countries, PLP in Chile, and DOASA in New Zealand. We do not consider these tools here because they are neither freely available nor open source and are tailored to specific applications. In the following, we describe the open-source libraries, focusing on the most widely used ones.

SDDP.jl \citep{DowsonKapelevich2021} is the most widely used open-source implementation of SDDP. It is written in Julia using the modeling language JuMP and represents problems as policy graphs \citep{Dowson2020}, which include linear, Markovian, and cyclic graphs, thereby addressing infinite horizon problems. It offers a wide range of risk measures and duality handlers for integer variables in the spirit of SDDiP, supports threaded and asynchronous parallelism, and can be used with any solver supported by JuMP. SDDP.jl is actively maintained and serves as the basis for several other packages, such as those for the New Zealand power system, power network models, and mixed-integer and nonconvex problems \citep{FullnerRebennack2022,FullnerSunRebennack2026}.

MSPPy \citep{DingAhmedShapiro2019} is a Python package built on the Python interface of Gurobi. It supports stagewise independent and Markov chain uncertainty, mean-CVaR risk aversion, SDDiP with several types of cuts, periodic infinite horizon problems, and parallel forward and backward passes. MSPPy has not been updated since 2021 and requires a Gurobi license.

StOpt \citep{GevretEtAl2018} is a C++ library with Python bindings developed at EDF for stochastic control problems. In addition to regression-based dynamic programming and semi-Lagrangian methods, it includes an SDDP module for high-dimensional storage management problems that is parallelized with OpenMP and MPI.

Besides these three libraries, there are several lesser-known or more specialized implementations, primarily for hydrothermal planning in Brazil or for educational purposes.

\section{Design and Implementation} \label{sec:design}
\fsddp{} is a library for Markovian SDDP on scenario lattices that aims to be fast, numerically stable, reproducible, and easy to use for the problem class most relevant in applications. In this section, we describe the scope of the library and how it achieves these goals. We start by defining the class of problems that \fsddp{} solves in Section~\ref{sec:scope}. The running time of SDDP is essentially the number of nodal problem solves times the average time per solve, as the runtime of the solves dominates all other operations. Section~\ref{sec:fast_solves} therefore discusses how \fsddp{} reduces the time per solve, while Section~\ref{sec:fewer_solves} describes the algorithmic choices that reduce the number of solves. Section~\ref{sec:control_variate} introduces a control variate that enables more accurate convergence checks, certifying convergence after fewer iterations. Section~\ref{sec:robustness} is devoted to numerical robustness, and Section~\ref{sec:reproducibility} is dedicated to reproducibility. Finally, Section~\ref{sec:interface} describes the modeling interface, while Section~\ref{sec:availability} covers implementation details and licensing.

\subsection{Scope} \label{sec:scope}
\fsddp{} solves finite horizon multi-stage stochastic linear programs of the form \eqref{eq:msp} with linear stage problems \eqref{eq:linear}, where the randomness follows a Markov process. The randomness may influence every coefficient of the stage problems, including objective coefficients, bounds, right-hand sides, and the constraint matrix.

The central construct of \fsddp{} is the scenario lattice. The user specifies a stochastic process either directly or via sampled scenarios, and \fsddp{} discretizes it into a lattice with a given number of nodes per stage. Nodes are placed by a stochastic approximation algorithm that approximately finds an optimal quantization of the marginal distributions in the sense of the Wasserstein distance \citep{LohndorfWozabal2021}. Stagewise independent processes are a special case in which all nodes of a stage share the same transition probabilities, and \fsddp{} exploits this structure by sharing cuts between the nodes of a stage for these problems. 

By default, \fsddp{} samples one path per iteration in the forward pass and uses the resulting trial point to add one cut to the value function at every node in the backward pass. Besides the risk-neutral objective, \fsddp{} supports the nested risk measure $(1-\lambda)\,\Ed + \lambda\,\mathrm{CVaR}_\alpha$ and the worst case among the successors of a node.

Since the bounds of SDDP are relative to the scenario lattice, \fsddp{} evaluates policies on paths sampled from the underlying continuous process or out-of-sample data obtained from another source as well to measure the out-of-sample quality of the policy. To this end, for every out-of-sample scenario in each stage, the realization is mapped to the nearest node of the lattice, the stage problem is solved using the realized randomness of the corresponding stage and the value function of the nearest node \citep{LohndorfShapiro2019,TercaWozabal2021}.

To benchmark the policies of SDDP, \fsddp{} implements three classical bounds used in stochastic programming. The expected value problem replaces the random future with its expectation. The lookahead policy solves a deterministic problem over the remaining horizon in every stage, with forecasts updated based on the observed state, i.e., a rolling horizon or model predictive control policy. The clairvoyant solution uses perfect foresight on sampled scenario paths. Clearly, the first two are pessimistic bounds on an optimal stochastic policy, while the third is an optimistic bound.

\fsddp{} deliberately does not support integer variables, infinite horizon problems, or nonconvex stage problems. These extensions are covered by other libraries, most notably SDDP.jl.

\subsection{Fast LP Solves} \label{sec:fast_solves}
The core of \fsddp{} is written in C++17 and solves the stage problems \eqref{eq:stage_lp} using the dual simplex method of the open-source solver Clp \citep{ForrestClp} and thus requires no commercial solver license. Since the LP solver accounts for most of the training time, a main objective is to minimize the work per solve. To this end, \fsddp{} avoids rebuilding LPs, tries to reduce the number of simplex iterations per solve, and processes independent solves in parallel.

The backward pass is parallelized over the nodes of a stage. It is stage-synchronous, i.e., a pool of persistent worker threads solves the nodes of a stage in parallel, and the next stage starts only after all nodes of the current stage are finished. In contrast to asynchronous schemes, every cut is computed from the latest cuts of all successor nodes. The construction of the lattice and the simulation of policies are parallelized as well.

To avoid rebuilding LPs, every thread keeps one LP per stage in memory, which it builds once and modifies only when it moves from one node to another. All random coefficients of a stage are stored in the corresponding lattice node, which \fsddp{} writes once per node into a vector of coefficients. Switching between nodes then only writes this vector into the LP through the modification interface of Clp. Cuts are stored in a block of preallocated rows of the LP, whose entries in the columns of $\theta$ and $x_t$ are allocated in advance, so that adding a cut amounts to overwriting $\dim(x_t) + 1$ numbers. The block doubles in size when it is full and never shrinks. Since unused rows slow down the simplex method, the initial block is small. In our experiments, this is the most important of the choices concerning the stage LPs (see Appendix~\ref{app:ablation}).

To keep the number of simplex iterations low, \fsddp{} stores the final basis of every node and starts each solve of a node from this basis. Note that successive solves of a node differ only in the incoming state $x_{t-1}$, which enters the right-hand side, and in the cuts added since the last solve. The stored basis therefore typically remains dual feasible, and the dual simplex method needs only a few iterations to restore primal feasibility. For such short runs, Dantzig pricing is faster than the more elaborate steepest edge pricing. Moreover, \fsddp{} avoids repeated memory allocation in the LU factorization. By default, Clp allocates and frees the work arrays of its factorization at every refactorization, which, for small LPs, takes a considerable share of the factorization time. To avoid this cost, in \fsddp{} every thread owns a single factorization object with persistent work arrays that it uses for all LPs it solves.

Another goal of \fsddp{} is to keep its memory footprint small, even for lattices with many nodes and long training runs. Cuts are stored compactly as arrays of coefficients and intercepts, and the stages of stagewise independent processes retain only one row of transition probabilities.

Finally, \fsddp{} and Clp are compiled using link-time and profile-guided optimization. The training loop runs entirely in the compiled core without holding Python's global interpreter lock. Results are passed to NumPy without copying, ensuring that the Python interface adds no measurable overhead.

\subsection{Fewer LP Solves} \label{sec:fewer_solves}
The number of LP solves needed to reach a given optimality gap depends on the number of cuts that the algorithm generates per iteration and on how useful these cuts are. \fsddp{} keeps the cut approximations compact, strengthens existing cuts by experience replay, and stops the training as soon as a convergence test certifies the gap.

To keep the value function approximations compact, \fsddp{} implements three rules to remove cuts. These include a one-point dominance rule that deletes cuts dominated by a new cut at their own trial point, the Level~1 dominance rule of \citet{DeMatosPhilpottFinardi2015}, which retains only cuts that are the best at one or more of the trial points, and an activity rule that removes cuts that are not binding in the solves of a node for a given number of iterations. Level~1 dominance is the default. Without cut selection, the bound improves considerably more slowly in long runs (see Appendix~\ref{app:ablation}). Furthermore, \fsddp{} adds a new cut only if it improves the approximation at its trial point by more than $\tau |\bar z^k|$, where $\bar z^k$ is the current optimistic bound. Cuts that hardly change the approximation are thus not added, which keeps the nodal problems small. As in \citet{LohndorfWozabalMinner2013}, the neglected improvements add up over the stages, so that the loss in policy value is bounded by $(T-1)\tau|\bar z^k|$, which is negligible for the default value $\tau = 10^{-9}$.

To strengthen existing cuts, \fsddp{} implements the experience replay of \citet{AvilaPapavasiliouLohndorf2024}, which tightens cuts at a batch of stored trial points every few iterations. On lattices, the batch can be chosen cyclically, randomly, from the most recent points, or according to the gap between the cut approximation and the newly computed cuts, which we weight with the probabilities of the nodes of a stage.

Finally, \fsddp{} stops the training as soon as a statistical test indicates that the value of the policy is within a relative tolerance of the optimistic bound \citep{Shapiro2011}. More specifically, denote by $\mu^k$ the expected profit of the policy after iteration $k$, by $G^k = (\bar z^k - \mu^k)/|\bar z^k|$ the relative gap between the bounds, and by $\varepsilon$ the tolerance. A test simulates the policy on $n$ paths with mean profit $m_n$ and standard deviation $s_n$ and passes if
\begin{equation} \label{eq:stopping_test}
	m_n - q_\gamma \frac{s_n}{\sqrt{n}} \geq \bar z^k - \varepsilon |\bar z^k|,
\end{equation}
where $q_\gamma$ is the $\gamma$-quantile of the standard normal distribution. Since the left-hand side is a one-sided lower confidence bound for $\mu^k$ at the level $\gamma$, a test passes a policy with $G^k > \varepsilon$ with a probability of at most $1-\gamma$.

Since the simulations for the convergence tests are expensive, \fsddp{} does not test in every iteration but instead triggers tests using two mechanisms. Firstly, after each iteration, \fsddp{} screens the profits of the forward passes from the last $w$ iterations using the criterion \eqref{eq:stopping_test}, which requires no additional LP solves. Only if the screen passes, the current policy is tested on the test paths. Since consecutive screens are highly correlated, a test in iteration $k'$ is followed by the next test at the earliest in iteration $\max\{k' + w, \lceil (1+g) k' \rceil\}$ with $g\geq 0$.

Since the screen uses only $w$ profits, it may fail by chance for many iterations, even with a good policy. Therefore, \fsddp{} additionally triggers tests in iterations $50$, $100$, $200$, and so on, regardless of the screen. The relative spacing $g$ allows the number of tests to grow only logarithmically with the number of iterations, thus limiting the effort required for the tests.

Any convergence test triggered by the above mechanisms starts with $n=1{,}000$ paths and doubles the sample size until the half-width $h_n = q_\gamma s_n/\sqrt{n} \leq \frac{\varepsilon}{4} |\bar z^k|$ is achieved, the test fails early, or it reaches the maximum sample size, which by default is $100{,}000$ paths. The test fails early if the upper end $m_n + q_{\gamma_f} s_n/\sqrt{n}$ of a confidence interval at the level $\gamma_f$ lies below the target $\bar z^k - \varepsilon |\bar z^k|$. 

The choice of the required half width is motivated as follows: assume that a policy is at half the tolerance after $k$ iterations, i.e., $G^k = \varepsilon/2$ or, equivalently, $\mu^k = \bar z^k - \frac{\varepsilon}{2} |\bar z^k|$. Then, the sample mean satisfies $m_n \geq \mu^k - h_n$ with probability $\gamma$, which implies
\begin{equation*}
	m_n - h_n \geq \mu^k - 2h_n = \bar z^k - \frac{\varepsilon}{2} |\bar z^k| - 2h_n \geq \bar z^k - \varepsilon |\bar z^k|,
\end{equation*}
where the last inequality follows from $h_n \leq \frac{\varepsilon}{4} |\bar z^k|$. Hence, in this case, the test passes with a probability of at least $\gamma$, and a policy with a smaller gap passes with an even higher probability.
 
The above guarantee holds for each convergence test separately, which is in line with \citet{Shapiro2011} and \citet{HomemDeMelloDeMatosFinardi2011} who discuss error probabilities of a single SDDP convergence test. However, SDDP typically tests for convergence several times until a test passes. If every test simulates new independent paths, the errors of the tests would also be independent, and the chance of accepting a policy that has not yet converged grows with the number of convergence checks. Therefore, any policy eventually passes one of the tests almost surely. \citet{Morton1998} discusses this effect in the context of sampling-based stochastic programming algorithms and proposes allowing the sample size to grow with the iterations so that the error probabilities of all iterations sum up to the desired level. \citet{BayraksanMorton2011} extend this approach to a sequential sampling procedure for two-stage stochastic programs. To the best of our knowledge, these ideas have not been applied to the stopping rules of SDDP.

\fsddp{} avoids the problem of repeated tests by drawing a single sequence of test paths, with each test using the respective number of initial paths from this set. This makes the errors of different tests strongly positively correlated. In particular, if all tests evaluate the same policy on the same paths, they either pass or fail together, and the probability that a run stops at a policy with $G^k > \varepsilon$ is at most $1-\gamma$, regardless of the number of tests. Since the policy changes between tests and tests may use different numbers of paths, part of the error is specific to each test. The error probability, therefore, lies between $1-\gamma$ and that of independent samples. The next section discusses how to address this remaining inaccuracy in a statistically sound manner. 

\subsection{A Control Variate for the Convergence Check} \label{sec:control_variate}
In this section, we describe how to decrease the variance of the statistic computed in the convergence checks, thereby obtaining more reliable results for convergence checks. To the best of our knowledge, we are the first to apply this idea to SDDP convergence checks. 

The classic convergence check compares the optimistic bound with the sampled objective of simulated paths. The variance of this estimate grows with the spread of the outcomes under the policy, which does not vanish as SDDP converges. Therefore, small optimality gaps are hard to certify with a reasonable number of samples. In this section, we derive an alternative unbiased estimator of the value of the current policy such that the variance is primarily driven by the approximation error. This reduces the variance without significantly increasing the cost of convergence checks, making the checks more precise and lowering the overall computation time of the algorithm as convergence is certified earlier. The construction is an instance of the approximating martingales of \citet{HendersonGlynn2002}.

For the following analysis, we consider the state of SDDP after iteration $k$ and drop the iteration index of the approximations: Every node $\xi_{ti}$ holds its own cut approximation $\overline{\Vc}_t(\cdot, \xi_{ti})$ of $\Vc_t(\cdot, \xi_{ti})$, and $\overline{V}_t(\cdot, \xi_{ti})$ denotes the optimal value of \eqref{eq:stage_lp} with the cuts of node $\xi_{ti}$. 

Now consider a path simulated on the lattice in a forward pass used for a convergence check. We write $\Ed_{t-1}[\cdot] = \Ed[\cdot \mid \Fc_{t-1}]$ for the conditional mean and $\mathrm{Var}_{t-1}$ for the conditional variance. Along the path, the policy chooses an optimal solution $x_t$ by solving \eqref{eq:stage_lp} so that $x_{t-1} \triangleleft \Fc_{t-1}$. We denote by $z = \sum_{t=1}^T \Pi_t(x_t, \xib_t)$ the profit of the path, by $\mu = \Ed[z]$ the value of the policy, and by $\bar z = \overline{V}_1(x_0, \xi_1)$ the optimistic bound. 

Furthermore, let
\begin{equation} \label{eq:cv_tilde}
	\widetilde{\Vc}_{t-1}(x, \xi_{t-1,i}) = \sum_{j \in [J_t]} p_{tij} \overline{V}_t(x, \xi_{tj})
\end{equation}
be the expected optimal value of the stage problems of the successors of node $\xi_{t-1,i}$ with their current cuts. Note that $\widetilde{\Vc}_{t-1}$ differs from the cut approximation $\overline{\Vc}_{t-1}$ of the node itself. More specifically, $\widetilde{\Vc}_{t-1}(\cdot, \xi_{t-1,i})$ agrees with $\overline{\Vc}_{t-1}(\cdot, \xi_{t-1,i})$ at a trial point right after the backward pass computes a cut at this point but may be lower at other points. Hence, as long as no cuts are removed, $\widetilde{\Vc}_{t-1} \leq \overline{\Vc}_{t-1}$. Since $\overline{V}_t \geq V_t$, it holds that $\widetilde{\Vc}_{t-1} \geq \Vc_{t-1}$.

The following lemma facilitates a decomposition of the estimator for $z$, which in turn enables a decomposition of the variance.
\begin{lemma} \label{lem:telescope}
	For every path,
	\begin{equation} \label{eq:telescope}
		z = \bar z + \sum_{t=2}^T \left( \eta_t - \Delta_t \right),
	\end{equation}
	where
	\begin{equation*}
		\eta_t = \overline{V}_t(x_{t-1}, \xib_t) - \widetilde{\Vc}_{t-1}(x_{t-1}, \xib_{t-1}), \qquad \Delta_t = \overline{\Vc}_{t-1}(x_{t-1}, \xib_{t-1}) - \widetilde{\Vc}_{t-1}(x_{t-1}, \xib_{t-1}).
	\end{equation*}
	Furthermore, $\Ed_{t-1}[\eta_t] = 0$ and hence $\bar z - \mu = \Ed\left[ \sum_{t=2}^T \Delta_t \right]$.
\end{lemma}

\begin{proof}
	We have $\overline{V}_t(x_{t-1}, \xib_t) = \Pi_t(x_t, \xib_t) + \overline{\Vc}_t(x_t, \xib_t)$ for all $t \in [T]$, and summing over $t$ yields
	\begin{equation*}
		\sum_{t=1}^T \overline{V}_t(x_{t-1}, \xib_t) = z + \sum_{t=2}^{T} \overline{\Vc}_{t-1}(x_{t-1}, \xib_{t-1}) \Leftrightarrow z = \bar z + \sum_{t=2}^{T} \left( \overline{V}_t(x_{t-1}, \xib_t) - \overline{\Vc}_{t-1}(x_{t-1},\xib_{t-1}) \right)
	\end{equation*}
	which is \eqref{eq:telescope} by the definitions of $\eta_t$ and $\Delta_t$. Clearly, $\Ed_{t-1}[\overline{V}_t(x_{t-1}, \xib_t)] = \widetilde{\Vc}_{t-1}(x_{t-1}, \xib_{t-1})$, hence $\Ed_{t-1}[\eta_t] = 0$ and the last claim follows by taking expectations in \eqref{eq:telescope}.
\end{proof}

We refer to $\eta_t$ as the \emph{transition noise} intrinsic to the problem and to $\Delta_t$ as the \emph{local gap} of the cut approximation at the state visited in stage $t-1$. If no cuts are removed, then $\Delta_t \geq 0$, and the policy attains $\mu = \bar z$ if and only if all gaps vanish. 

Because of $\Ed_{t-1}[\eta_t] = 0$, $\eta_t$ is uncorrelated with every $\Fc_{t-1}$-measurable random variable and in particular with $\eta_s$ for $s \neq t$ and $\Delta_s$ for $s \leq t$. Together with \eqref{eq:telescope} and 
\begin{equation*}
	\Ed[\eta_t^2] = \Ed[\Ed_{t-1} [\eta_t^2] ] = \Ed[\mathrm{Var}_{t-1}(\eta_t) ] = \Ed[\mathrm{Var}_{t-1}(\overline{V}_t(x_{t-1}, \xib_t))],
\end{equation*}
this yields the variance decomposition
\begin{equation} \label{eq:var_z}
	\mathrm{Var}(z) = \mathrm{Var}\left( \sum_{t=2}^T \Delta_t \right) + \sum_{t=2}^T \Ed\left[ \mathrm{Var}_{t-1}\left( \overline{V}_t(x_{t-1}, \xib_t) \right) \right] - 2 \sum_{2 \leq t < s \leq T} \mathrm{Cov}(\eta_t, \Delta_s).
\end{equation}
Note that the first term is driven by the local errors in the value function approximation, while the last term is influenced by the interaction of these errors with the transition noise. Both terms vanish if the approximation is exact along the paths, i.e., if $\Delta_t \equiv 0$ for all $t$. The second term, however, is the expected spread of the values of the successors of the visited nodes. This variance is a property of the problem rather than the approximation, i.e., it persists even after convergence. It is this noise that the centered controls of the following lemma reduce. The main idea is to obtain an estimator of $\mu$ with a lower variance by subtracting an approximation of $\eta_t$ whose conditional mean is zero.

\begin{lemma} \label{lem:centred}
	For $t = 2, \ldots, T$ and $j \in [J_t]$, let $h_t(\cdot, \xi_{tj})$ be surrogates of $\overline{V}_t(\cdot, \xi_{tj})$ independent of the sample. Defining $e_t = h_t - \overline{V}_t$ and $C_t = h_t(x_{t-1}, \xib_t) - \Ed_{t-1}[h_t(x_{t-1}, \xib_t)]$, we get that $\Ed_{t-1}[C_t] = 0$, and the adjusted profit $\hat z = z - \sum_{t=2}^T C_t$ satisfies $\Ed[\hat z] = \mu$. Furthermore,
	\begin{equation} \label{eq:adjusted}
		\hat z = \bar z + \sum_{t=2}^T \left( \zeta_t - \Delta_t \right),
	\end{equation}
	where $\zeta_t = \eta_t - C_t = -\left( e_t(x_{t-1}, \xib_t) - \Ed_{t-1}[e_t(x_{t-1}, \xib_t)] \right)$ and $\Ed_{t-1}[\zeta_t^2] = \mathrm{Var}_{t-1}(e_t(x_{t-1}, \xib_t))$.
\end{lemma}
\begin{proof}
	Clearly, $\Ed_{t-1}[C_t] = 0$ and thus $\Ed[\hat z] = \mu$. Equation \eqref{eq:adjusted} follows from \eqref{eq:telescope} and the definitions of $\eta_t$ and $e_t$, and the last claim follows from $\Ed_{t-1}[\zeta_t] = 0$.
\end{proof}

By the same argument as for \eqref{eq:var_z}, the variance of the adjusted profit is
\begin{equation} \label{eq:var_zhat}
	\mathrm{Var}(\hat z) = \mathrm{Var}\left( \sum_{t=2}^T \Delta_t \right) + \sum_{t=2}^T \Ed\left[ \mathrm{Var}_{t-1}\left( e_t(x_{t-1}, \xib_t) \right) \right] - 2 \sum_{2 \leq t < s \leq T} \mathrm{Cov}(\zeta_t, \Delta_s).
\end{equation}
Comparing \eqref{eq:var_z} and \eqref{eq:var_zhat}, the control replaces the spread of the successors' values with the spread of the surrogates' errors, while the first term, which is due to the local gaps, remains unchanged. Note that only the spread matters, not the level, i.e., surrogates that are off by the same amount for all successors remove the transition noise completely. 

To obtain surrogates, \fsddp{} uses the cuts obtained for $\overline{V}_t$ during the backward pass. More specifically, in iteration $\kappa$, the backward pass solves every node $\xi_{tj}$ at the trial point $\hat x_{t-1}^\kappa$ and obtains the value $v_{tj}^\kappa$ and the supergradient $g_{tj}^\kappa$ of $\overline{V}_t^{\kappa+1}(\cdot, \xi_{tj})$. We store these pre-decision value function cuts for every node for the $m$ iterations and define the surrogates for $\overline{V}_t$ as their minima, i.e., 
\begin{equation} \label{eq:bundle}
	h_t(x, \xi_{tj}) = \min_{\kappa} \left\{ v_{tj}^\kappa + (g_{tj}^\kappa)^\top (x - \hat x_{t-1}^\kappa) \right\},
\end{equation}
where $h_t \equiv 0$ as long as no cut is stored. If cuts are only added, the functions $\overline{V}_t$ can only decrease from one iteration to the next. All stored cuts remain above the current $\overline{V}_t$, i.e., $e_t \geq 0$, where $\delta_{tj}^\kappa = v_{tj}^\kappa - \overline{V}_t(\hat x_{t-1}^\kappa, \xi_{tj}) \geq 0$ is the \emph{staleness} of cut $\kappa$.

\begin{proposition} \label{prop:bundle}
	If cuts are not deleted and $\Lambda \geq 0$ is larger than the Lipschitz constant of  $\overline{V}_t(\cdot, \xi_{tj})$ on a convex set containing $x$ and the trial points $\hat x_{t-1}^\kappa$, and $\|g_{tj}^\kappa\|_* \leq \Lambda$ for all $\kappa$, then
	\begin{equation*}
		0 \leq e_t(x, \xi_{tj}) \leq \min_{\kappa} \left( \delta_{tj}^\kappa + 2 \Lambda \|x - \hat x_{t-1}^\kappa\| \right).
	\end{equation*}
	Consequently, $\Ed_{t-1}[\zeta_t^2] \leq \max_{j : p_{tij} > 0} \min_{\kappa} \left( \delta_{tj}^\kappa + 2 \Lambda \|x_{t-1} - \hat x_{t-1}^\kappa\| \right)^2$ if $\xib_{t-1} = \xi_{t-1,i}$.
\end{proposition}
\begin{proof}
	Adding and subtracting $\overline{V}_t(\hat x_{t-1}^\kappa, \xi_{tj})$ from the difference for every cut yields
	\begin{align*}
		v_{tj}^\kappa + (g_{tj}^\kappa)^\top (x - \hat x_{t-1}^\kappa) - \overline{V}_t(x, \xi_{tj}) & = \delta_{tj}^\kappa + \left[ \overline{V}_t(\hat x_{t-1}^\kappa, \xi_{tj}) - \overline{V}_t(x, \xi_{tj}) \right] + (g_{tj}^\kappa)^\top (x - \hat x_{t-1}^\kappa) \\
		& \leq \delta_{tj}^\kappa + 2 \Lambda \|x - \hat x_{t-1}^\kappa\|,
	\end{align*}
	where the last step is due to Hölder's inequality. The second claim follows immediately.
\end{proof}

Proposition~\ref{prop:bundle} bounds the spread of the outcomes by two quantities that measure the quality of the approximation: the distance of the visited state from the nearest trial point and the staleness of the cuts. Both tend to decrease as SDDP converges, since the trial points of recent iterations lie in the region of the state space that the current policy visits and since the approximations change less and less. The control becomes effective when the transition noise, which does not decrease, begins to dominate the variance of $z$. A variance ratio $\rho = \mathrm{Var}(\hat z) / \mathrm{Var}(z) < 1$ reduces the number of test paths needed for a given precision by a factor of $\rho$ and narrows the confidence band of the screen by a factor of $\sqrt{\rho}$.

By default, \fsddp{} uses the adjusted profits both in the screen that triggers the convergence checks as well as in the subsequent convergence checks themselves. The use of the surrogate in the screen is valid since the cuts of an iteration are computed during its backward pass, i.e., after its forward pass, ensuring that the $h_t$ are fixed before the path is drawn.  

\fsddp{} offers three settings that determine which cuts every node stores to build the $h_t$. The first setting stores the cuts of the last $m$ iterations, bounding memory usage and computational complexity of $h_t$. The second setting is the most accurate and stores all cuts. The third setting applies the Level~1 dominance rule and retains the trial points at which its cuts are computed, selecting the cut with the lowest value for each of these points. A cut is removed as soon as it is not the lowest at any stored trial point.

While the control variate approach significantly reduces the variance of the sampled bound, it weakens the correlation between the errors of consecutive tests based on the set of fixed test paths. More specifically, the surrogates are built from the cuts of recent iterations, which introduces noise into the measurement that results in different adjusted profits $\hat z$ even for identical policies. This reintroduces the problem with repeated tests discussed in the last section.

We therefore propose to spread the error probability $1-\gamma$ over the tests of a run, similar to the growing sample sizes of \citet{Morton1998} and the error spending in group sequential tests \citep{LanDeMets1983}. More specifically, the $j$-th test of a run uses the level
\begin{equation} \label{eq:spending}
	\gamma_j = 1 - \frac{1-\gamma}{j(j+1)}
\end{equation}
instead of $\gamma$ in \eqref{eq:stopping_test} and in the half-width $h_n$. Therefore, regardless of the dependence between the tests, the probability that a run stops at a policy whose gap exceeds the tolerance satisfies 
\begin{align*}
	\Pd\Big(\bigcup_{j \geq 1} \big\{ \text{test } j \text{ passes and } G^{k_j} > \varepsilon \big\}\Big) & \leq \sum_{j \geq 1} \Pd\big(\text{test } j \text{ passes and } G^{k_j} > \varepsilon\big) \\
	& \leq \sum_{j \geq 1} (1-\gamma_j) = (1-\gamma) \sum_{j \geq 1} \Big(\frac{1}{j} - \frac{1}{j+1}\Big) = 1-\gamma.
\end{align*}
The price of the guarantee is that the quantiles $q_{\gamma_j}$ and with them, the sample sizes required for a given precision increase with $j$. However, as we show in Section~\ref{sec:cv}, the variance reduction achieved with the control variate counteracts this effect. Without the control variate, \fsddp{} tests at the level $\gamma$ every time and relies on the strong correlation of the errors that the fixed test paths induce.

\subsection{Numerical Robustness} \label{sec:robustness}
The cuts of SDDP can have coefficients that differ by several orders of magnitude. This causes numerical difficulties for LP solvers, which may result in inaccurate duals, producing invalid cuts and bounds. \fsddp{} therefore protects the stage problems through several measures.

First, \fsddp{} cleans cuts by setting a coefficient $\beta_{tlj}$ to zero if it is negligible compared to the largest coefficient of the cut or if its largest effect on the cut over the bounds of $x_{tj}$ in the model is negligible compared to the value of the cut at its trial point. Such coefficients hardly change the cut but widen the range of coefficients in the stage problems. To keep the cut valid, the intercept $\alpha_{tl}$ is increased by the largest value of the dropped term $\beta_{tlj} x_{tj}$ over the bounds of $x_{tj}$. The cleaned cut is therefore still an upper bound on $\Vc_t$. If $x_{tj}$ is unbounded in the direction in which $\beta_{tlj} x_{tj}$ grows, the coefficient is kept regardless of its size. In particular, the cleaning does not use the artificial bounds described below.

Second, every cut row is divided by the smallest power of two that is at least as large as its largest absolute coefficient. This scaling is precise in floating point arithmetic and makes the primal feasibility tolerance of the LP solver relative to the size of the row. The built-in scaling of Clp is switched off because it does not speed up the solutions and can report optimality for LPs that are optimal only in their scaled form. Furthermore, unbounded state variables receive artificial bounds in the first iterations during which the cuts do not yet bound the stage problems.

Finally, \fsddp{} prevents failed solves and recovers from them. Clp adapts some of its internal parameters during difficult solves and retains them for later solves. \fsddp{} resets these parameters before each solve, ensuring that a difficult solve does not affect the subsequent ones. If a solve fails, \fsddp{} attempts a series of increasingly expensive remedies: a re-solve with artificial bounds, the dual simplex method with steepest edge pricing, the primal simplex method from a slack basis, and finally a rebuild of the LP.

\subsection{Reproducibility} \label{sec:reproducibility}
For a given seed, \fsddp{} produces bit-identical results for any number of threads, i.e., the same bounds, cuts, policies, and simulations, whether it runs on one core or many. This is not the case for parallel implementations of SDDP in general, as stage problems are often degenerate. The optimal vertex found by the simplex method depends on the starting basis, which in turn depends on the node that the thread has solved before. Different vertices lead to different cuts and thus to different iterates.

To achieve reproducibility, each solve starts from the stored basis of its node rather than from the basis that the thread left behind. The cut pools are updated in a fixed order that does not depend on the number of threads. If two cuts take the same value at a trial point, the cut that was added first counts as the best one at that point. The internal random state of the LP solver is reset before every solve, and every parallel task draws from its own random stream derived from the seed. The random number generators and samplers are implemented in \fsddp{} itself, so that a seed yields the same random numbers on all platforms. Policies can be saved to and restored from binary files, which include the LP state, i.e., the positions of the cuts in the LP and the stored bases, so that a restored policy reproduces the decisions of the original one exactly.

\subsection{Modeling Interface} \label{sec:interface}
The \fsddp{} solver comes with a high-level modeling language in Python. Decision variables are assigned to stages, while random data enter through named random variables that refer to the state variables of the stochastic process. Using operator overloading, arithmetic operations on variables create linear expressions, and comparisons between expressions form constraints. \fsddp{} identifies the resource state $x_{t}$ as the decision variables that appear in the constraints of later stages, and it constructs stage problems, coupling constraints, and cuts automatically. The users do not need to concern themselves with the details of the decomposition.

Stochastic inputs are built from a range of standard distributions and stochastic processes. Conditional expectations for the lookahead benchmark are available in closed form for most of these processes. Alternatively, the user can import scenarios simulated from an external source to generate scenario lattices. Solution objects, as well as out-of-sample simulations, provide decisions, stage objectives, dual values, and shadow prices of the state variables as data frames. The library includes plotting functions for lattices, decisions, states, and shadow prices.

\begin{lstlisting}[float=t, style=vscode, caption={A multi-stage inventory problem in \fsddp{}.}, label={lst:quickstart}]
from fast_sddp import AutoregressiveModel, DecisionProblem, DynamicOptimizer, NormalDist, rand
import matplotlib.pyplot as plt

T, p, c, h = 12, 1.1, 0.9, 0.1              # months, price, cost, holding cost
model = DecisionProblem("inventory")        # maximizes by default
I = [model.add_variable(0, "I", lb=0, ub=100)] + [None] * (T - 1)
obj = -c * I[0]
for t in range(1, T):
    I[t] = model.add_variable(t, "I", lb=0, ub=100)    # inventory (state variable)
    b = model.add_variable(t, "b", lb=0)               # purchases
    s = model.add_variable(t, "s", lb=0)               # sales
    I[t] == I[t - 1] + b - s                           # inventory balance
    s <= I[t - 1]                                      # sell only what is in stock
    s <= rand("D")                                     # ... and at most the demand
    obj += p * s - c * b - h * (I[t - 1] - s)
model.obj = obj

# geometric random walk: ln D_t = ln D_{t-1} + e_t with e_t ~ N(-0.02, 0.2^2)
demand = AutoregressiveModel("D", initial_state=20.0, lag_coefficients=1.0,
                             error=NormalDist(mean=-0.02, std=0.2), kind="log")
opt = DynamicOptimizer(model, demand, nodes_per_stage=100, seed=1,    # builds the lattice
                       gap_tolerance=0.01)                            # stopping tolerance 1 %
opt.solve()                                                           # trains the policy
sim = opt.policy.simulate(sample_size=10000, process=demand, seed=2)  # out of sample

fig, (ax1, ax2) = plt.subplots(1, 2, figsize=(10, 4))
opt.plot_convergence(ax=ax1)                      # bounds and convergence checks
sim.plot_stage_objective(cumsum=True, ax=ax2)     # cumulative profit on 10,000 paths
\end{lstlisting}

\begin{figure}[t]
	\centering
	\includegraphics[width=\textwidth]{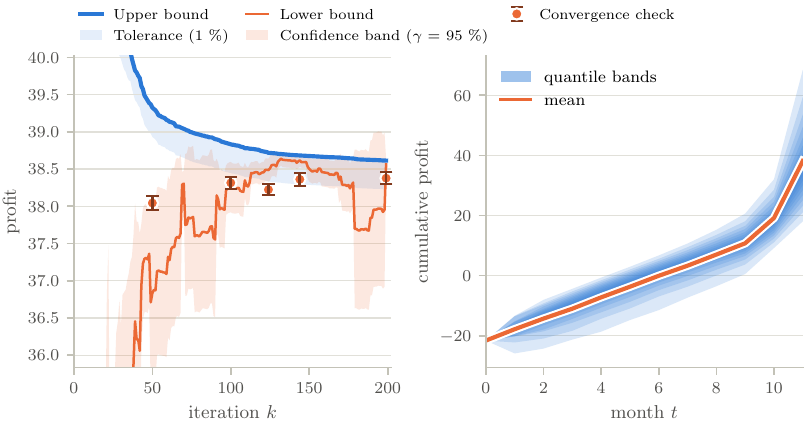}
	\caption{Output of the plotting commands of Listing~\ref{lst:quickstart}. Left: upper bound $\bar z^k$ with the tolerance band and the lower bound computed with confidence band from the forward passes of the last $20$ iterations. Right: cumulative profit on the $10{,}000$ out-of-sample paths. The line shows the mean and the shaded areas the nested quantile bands.}
	\label{fig:quickstart}
\end{figure}

Listing~\ref{lst:quickstart} shows a complete script for a multi-stage inventory problem in which a retailer buys goods, sells up to random demand that follows a geometric random walk, and carries unsold goods to the next period. \fsddp{} automatically discretizes the demand process into a scenario lattice, trains the policy on this lattice, and evaluates it on $10{,}000$ paths sampled from the demand process. The last three lines of the listing produce the plots in Figure~\ref{fig:quickstart} using the plotting functions of \fsddp{}. 

The training stops after $199$ iterations with an optimistic bound of $38.61$, when the fifth convergence test certifies that the gap of the policy on the lattice is at most $0.81$\%, i.e., within the tolerance of $1$\%. The value of the policy on the $10{,}000$ out-of-sample paths is $38.15 \pm 0.32$, with probability $95\%$. The value of the policy on the original demand process is therefore $1.2$\% below the optimistic bound, so the policy loses little when evaluated out-of-sample.

\subsection{License, Availability, and Implementation Details} \label{sec:availability}
\fsddp{} is open source under the MIT license. The source code is available on GitHub.\footnote{See \url{https://github.com/davidwozabal/fast_sddp}.} The package is published on PyPI and can be installed with \texttt{pip install fast\_sddp} from precompiled wheels for Python 3.11 to 3.15 on Linux (x86-64 and 64-bit ARM), macOS (Apple silicon and Intel), and Windows (x86-64). The wheels contain statically linked versions of Clp and CoinUtils, so no further software needs to be installed.

The library was developed with substantial involvement of Claude Code, which wrote most of the code, tests, and documentation under the author's direction. The author defined the scope, algorithms, and interface, decided all structural questions, and reviewed the results. The correctness of the library is established by about $600$ automated tests in C++ and Python, which, among other things, compare bounds with deterministic equivalent problems and closed-form solutions.

\section{Benchmarks} \label{sec:benchmarks}
In this section, we compare \fsddp{} with SDDP.jl, MSPPy, and StOpt on eight test problems. After describing the test problems in Section~\ref{sec:problems} and the libraries, the methodology, and the correctness checks in Section~\ref{sec:methodology}, we report computation times in Section~\ref{sec:times} and the effect of the control variate on the convergence check in Section~\ref{sec:cv}. Appendix~\ref{app:results} reports results for different lattice sizes and numbers of threads, and Appendix~\ref{app:ablation} presents an ablation study of the design choices of Section~\ref{sec:design}.

\subsection{Test Problems} \label{sec:problems}
The test problems come from energy, finance, and operations management, covering the main features of the problems within the scope of \fsddp{}. Detailed descriptions of all models, including formulations and code, can be found in the documentation of \fsddp{} (Section~\ref{sec:availability}).

The largest case is the long-term operational planning of the Brazilian interconnected power system of \citet{ShapiroTekayaDaCostaSoares2013} using the data from \citet{DingAhmedShapiro2019}. Four aggregated reservoirs and $95$ thermal plants cover the demand over $120$ monthly stages, and the logarithms of the four correlated inflows follow a periodic autoregressive process as in \citet{LohndorfShapiro2019}. The case thus combines a long horizon with stage problems of $133$ variables and $9$ constraints and a four-dimensional resource state. We refer to it as Brazil 120 and use a lattice with $50$ nodes per stage. We also solve a smaller version with $24$ stages and $20$ nodes per stage (Brazil 24), versions with $10$ to $1{,}000$ nodes per stage (Appendix~\ref{app:results}), and a version on the Markov chain with $100$ nodes per stage that \citet{DingAhmedShapiro2019} publish with MSPPy (Brazil SA100). 

Another large problem is a portfolio selection problem with an asset universe of 100 stocks included in the documentation of MSPPy: An investor rebalances a portfolio over $13$ weekly stages under proportional transaction costs, maximizing risk-adjusted terminal wealth. The returns are modeled by a one factor model, in which the market return follows an autoregressive process with GARCH errors and the idiosyncratic returns are independent normal. The random returns enter the constraint matrix, and the resource state consists of the $100$ positions in stocks as well as the money in the bank account. We model the lattice as the independent product of a lattice of market returns and its conditional variance with $20$ nodes per stage and a stagewise independent lattice of sampled idiosyncratic returns with $50$ nodes per stage, yielding a lattice with $1{,}000$ nodes per stage. We refer to it as the portfolio case. Its stage problems have $301$ variables and $101$ constraints.

Motivated by \citet{LohndorfWozabal2021}, the gas storage case models the valuation of a gas storage facility that trades on the spot market. Here, the gas price follows the two-factor model of \citet{SchwartzSmith2000} and enters the objective. The lattice is built on the two latent factors of the price model and has $12$ stages with $100$ nodes each. 

We also include three smaller problems from the \fsddp{} documentation, each with $12$ stages and $100$ nodes per stage: In the battery case, a battery trades on a power market in five minute steps over a horizon of one hour with prices in the objective that follow a linear autoregressive process. In the aggregate planning case, the decision maker chooses a production capacity in the first stage that can be used to produce a product to satisfy random demand, which follows a geometric random walk. Lastly, the inventory case is an inventory management problem with stagewise independent lognormal demand. 

Every case has a risk-neutral variant and a variant with the nested risk measure $(1-\lambda)\,\Ed + \lambda\,\mathrm{CVaR}_\alpha$ with $\alpha = 0.1$ and $\lambda = 0.25$, or $\lambda = 0.5$ for the gas storage case. The exceptions are Brazil SA100, for which we only solve the risk neutral problem, and the portfolio case, which we solve only with $\alpha = 0.25$ and $\lambda = 0.2$, since its risk neutral variant is trivial.

\subsection{Libraries and Methodology} \label{sec:methodology}
We compare \fsddp{} with the three open-source libraries SDDP.jl, MSPPy, and StOpt. SDDP.jl 1.15.0 runs on Julia 1.12.7 and JuMP 1.32 with HiGHS, its usual open-source solver, and with Gurobi 13.0.3. MSPPy uses Gurobi and runs serially, as its parallel mode was slower in our tests. We correct a bug in its nested CVaR, which places all successors that tie with the value at risk into the tail, thereby producing invalid cuts. The SDDP module of StOpt is a set of C++ interfaces rather than a solver with a modeling format. We therefore implement a generic optimizer for the stage problems against these interfaces, which solves the stage problems with the same version of Clp as \fsddp{}. Since the tree version of StOpt supports no risk measures, we run StOpt only on the risk-neutral problems.

To ensure that all libraries solve the same problems, we use one scenario lattice per case, which we build with \fsddp{}. This lattice is then used to create the problems for the other libraries. We verify that the LP files of the subproblems for selected nodes agree after renaming the variables and that chaining the stage problems along lattice paths into deterministic problems reproduces the perfect-foresight values of \fsddp{} to a precision of  $10^{-12}$. With a fixed seed, \fsddp{} yields bit-identical bounds with $1$, $2$, $4$, and $8$ threads on gas storage and both Brazilian cases.

All libraries receive the transition probabilities between the nodes of consecutive stages, i.e., every comparison uses the Markovian formulation, including cases with stagewise independent randomness. \fsddp{} detects stagewise independent randomness from the identical transition probabilities of their nodes and shares cuts between these nodes.

Every library operates with its default algorithmic settings. In particular, \fsddp{} uses Level~1 cut selection, SDDP.jl uses single cuts with level-one cut deletion and applies cuts at all nodes of a stage at every trial point, MSPPy does not select cuts, and StOpt utilizes one cut pool per node without selection. SDDP.jl runs with its threaded parallel scheme and with the settings that its documentation recommends for performance, i.e., the direct mode of JuMP and no numerical stability report. StOpt is designed to simulate many forward paths per iteration, and we adjust their number per case with hindsight, which favors StOpt.\footnote{StOpt simulates a batch of forward paths per iteration. On the four smaller cases, we run it with $25, 50, 100, \ldots$ paths per iteration, doubling the number at least until two consecutive runs are slower than the fastest run before them, and report the fastest run. For the Brazilian cases, which do not converge, we use $5, 10, \ldots, 2{,}560$ paths on Brazil 24 and $13, 25, 50, \ldots, 1{,}600$ paths on Brazil 120. For Brazil SA100, where an iteration takes minutes, we run it with $400$, $800$, and $1{,}600$ paths for five minutes and continue only the run with the best bound for the full hour. Figure~\ref{fig:bounds} shows at each wall time the best bound of these runs at that time, and Table~\ref{tab:policy} evaluates the run with the best bound at each wall time.}

All computations are performed on an otherwise idle MacBook Pro with $16$~GB of memory and an Apple M1 chip, which has four performance cores and four efficiency cores. \fsddp{}, SDDP.jl, and StOpt run with four threads unless stated otherwise. \fsddp{} and SDDP.jl run three times with different seeds, and we report the medians, except for the comparisons after the same wall time in Figure~\ref{fig:bounds} and Table~\ref{tab:policy}, where each library runs once. 

\subsection{Results of Solver Comparison} \label{sec:times}
In this section, we compare the selected libraries based on the cases discussed above. Since all implementations solve the same problem and yield the same solutions, we focus on computation speed. We distinguish two cases: either the bounds converge and all libraries approach the same optimum in a reasonable amount of time, which occurs for all problems except the Brazilian and portfolio cases, or they do not. 

For the first set of problems, the optimistic bounds of all libraries agree within a relative difference of at most $10^{-4}$, with the largest deviation of $6.7 \cdot 10^{-5}$ for MSPPy on gas storage with CVaR. We use the tightest final bound from all libraries as a common value for benchmarks. Since the libraries perform different amounts of work per iteration, we primarily compare them by the wall time from the start of the model build until the relative difference between the optimistic bound and the common value falls below $10^{-3}$. The results of this comparison are displayed in Table~\ref{tab:ttt}.

\begin{table}[t]
	\centering
	\small
	\begin{tabular}{llrrrrrr}
		\toprule
		& & \multicolumn{2}{c}{\fsddp{} (seconds)} & \multicolumn{4}{c}{multiple of the time of \fsddp{}} \\
		\cmidrule(lr){3-4} \cmidrule(lr){5-8}
		& & 1 thread & 4 threads & SDDP.jl & SDDP.jl & StOpt & MSPPy \\
		case & risk & & & HiGHS & Gurobi & & \\
		\midrule
		Inventory & neutral & 0.187 & 0.084 & 92.2 & 37.2 & 49.1 (800) & 5.1 \\
		 & CVaR & 0.182 & 0.082 & 96.5 & 43.5 & -- & 9.5 \\
		\addlinespace
		Gas storage & neutral & 0.351 & 0.161 & 27.7 & 17.6 & 41.9 (1600) & 9.2 \\
		 & CVaR & 5.83 & 2.13 & 28.1 & 17.1 & -- & 8.5 \\
		\addlinespace
		Battery & neutral & 0.197 & 0.092 & 26.2 & 18.6 & 9.6 (1600) & 9.0 \\
		 & CVaR & 0.622 & 0.266 & 9.0 & 7.0 & -- & 7.7 \\
		\addlinespace
		Aggregate planning & neutral & 0.406 & 0.172 & 23.6 & 16.0 & 23.6 (400) & 4.5 \\
		 & CVaR & 0.569 & 0.234 & 20.9 & 9.8 & -- & 9.7 \\
		\bottomrule
	\end{tabular}
	\caption{\label{tab:ttt} Time until the optimistic bound is within $0.1$\% of the common value of the final bounds: seconds for \fsddp{} and multiples of the time of \fsddp{} for the other libraries. MSPPy runs serially and is compared with \fsddp{} on one thread. Medians over three seeds for \fsddp{} and SDDP.jl. StOpt runs only the risk-neutral variants, with the best number of forward paths per iteration in brackets.}
\end{table}

In summary, \fsddp{} is the fastest library in every case. SDDP.jl needs $7.0$ to $43.5$ times as long to solve the same problems with Gurobi and $9.0$ to $96.5$ times with HiGHS. StOpt takes $9.6$ to $49.1$ times, and MSPPy takes $4.5$ to $9.7$ times as long as \fsddp{} with a single thread. Since StOpt solves the stage problems with the same version of Clp as \fsddp{}, this comparison separates the number of LP solves from the time per solve. In particular, we note that until the tolerance of $0.1$\% is reached, \fsddp{} needs $4.5$ to $24$ times fewer LP solves than StOpt and solves each LP $1.7$ to $2.1$ times faster.

\begin{figure}[t]
	\centering
	\includegraphics[width=\textwidth]{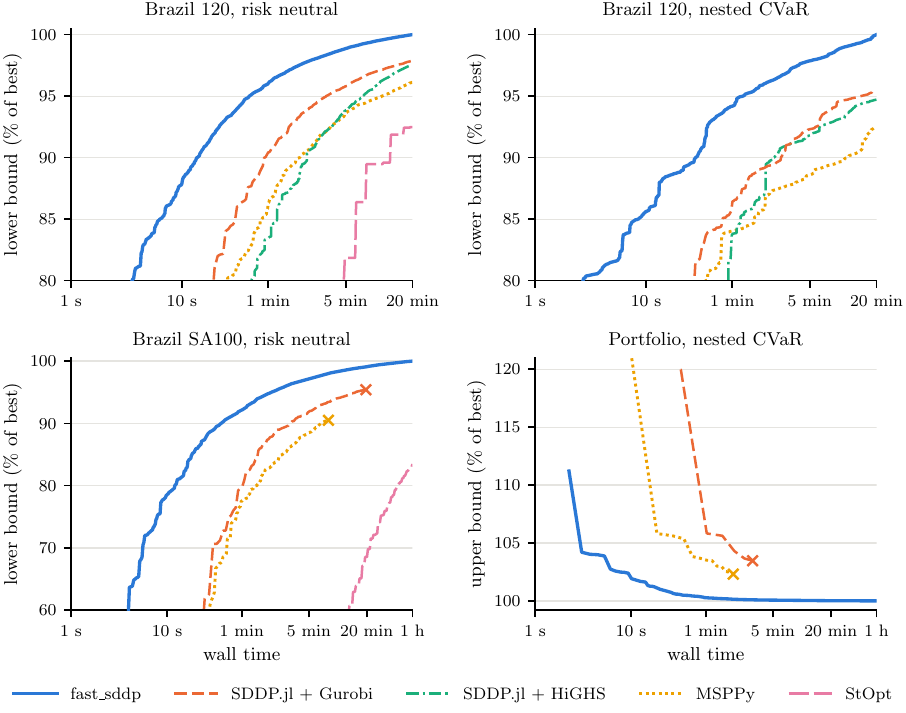}
	\caption{\label{fig:bounds} Bounds in \% of the best bound of all runs within the time limit. For StOpt, the best number of forward paths per iteration at each point in time, chosen in hindsight. Crosses mark the runs that we stop when the memory footprint exceeds $14$~GB.}
\end{figure}

For the Brazilian cases and the portfolio case, which do not converge, we compare the bounds achieved after $20$ minutes on Brazil 120 and after one hour on the two largest cases. We stop a run once its memory footprint exceeds $14$~GB, since the machine has $16$~GB of memory and the operating system starts swapping after that. Figure~\ref{fig:bounds} shows that on Brazil 120, \fsddp{} attains a higher bound after $5$ minutes than any other library after $20$ minutes for both risk measures. On Brazil SA100, the footprints of SDDP.jl and MSPPy exceed $14$~GB after $605$ and $247$ iterations, i.e., after about $20$ and $8$ minutes. \fsddp{} attains their last bounds after $140$ and $40$ seconds. StOpt remains far behind all other libraries on this case. On the portfolio case, the footprints of SDDP.jl and MSPPy exceed $14$~GB after $24$ and $13$ iterations, i.e., after about three and two minutes, and \fsddp{} attains their last bounds after $6$ and $10$ seconds.

These results can be explained by the fact that \fsddp{} can execute more SDDP iterations in a given time. Since the computation time is heavily dominated by the time for LP solves, differences in training times can be explained by differences in LP throughput. The LP throughput, in turn, depends on the organization of the computation, i.e., warm starts, keeping the stage problems in memory, and parallelization, as well as on the raw speed of the LP solver. The comparison with StOpt, which also uses Clp, isolates the former. 

\begin{table}[t]
	\centering
	\resizebox{\textwidth}{!}{%
	\begin{tabular}{llrrrrrrrrrr}
		\toprule
		& & & \multicolumn{2}{c}{\fsddp{}} & \multicolumn{2}{c}{SDDP.jl} & & LP solves & \multicolumn{3}{c}{peak memory (MB)} \\
		\cmidrule(lr){4-5} \cmidrule(lr){6-7} \cmidrule(lr){10-12}
		case & risk & iterations & 1 thread & 4 threads & HiGHS & Gurobi & MSPPy & ($10^3$/s) & \fsddp{} & SDDP.jl & MSPPy \\
		\midrule
		Inventory & neutral & 200 & 1.02 & 0.524 & 19.5 & 15.0 & 11.0 & 425 & 58 & 1768 & 806 \\
		 & CVaR & 300 & 1.48 & 0.771 & 37.8 & 39.7 & 29.5 & 433 & 58 & 2144 & 1020 \\
		\addlinespace
		Gas storage & neutral & 200 & 1.53 & 0.672 & 18.6 & 9.05 & 12.2 & 331 & 65 & 1270 & 802 \\
		 & CVaR & 1500 & 34.8 & 11.3 & 270 & 248 & 373 & 147 & 121 & 2967 & 4373 \\
		\addlinespace
		Battery & neutral & 300 & 1.96 & 0.915 & 26.4 & 16.6 & 21.0 & 365 & 63 & 1566 & 1011 \\
		 & CVaR & 1000 & 14.1 & 5.02 & 167 & 247 & 189 & 222 & 88 & 2767 & 2185 \\
		\addlinespace
		Aggregate planning & neutral & 500 & 6.80 & 2.50 & 48.4 & 27.8 & 49.8 & 223 & 82 & 1582 & 1636 \\
		 & CVaR & 800 & 6.77 & 2.76 & 85.7 & 66.2 & 140 & 322 & 72 & 2178 & 1942 \\
		\addlinespace
		Brazil 24 & neutral & 600 & 22.6 & 7.86 & 42.6 & 23.3 & 72.0 & 37 & 161 & 1459 & 1149 \\
		 & CVaR & 600 & 22.1 & 7.75 & 43.5 & 23.2 & 77.5 & 38 & 160 & 1355 & 962 \\
		\addlinespace
		Brazil 120 & neutral & 300 & 74.5 & 24.3 & 229 & 121 & 277 & 75 & 505 & 5543 & 8992 \\
		 & CVaR & 200 & 46.0 & 15.2 & 145 & 73.6 & 185 & 80 & 472 & 4857 & 7347 \\
		\addlinespace
		Brazil SA100 & neutral & 300 & 148 & 45.8 & -- & 248 & 726 & 79 & 663 & 10359 & 17838 \\
		Portfolio & CVaR & 100 & 375 & 104 & -- & -- & -- & 12 & 1237 & -- & -- \\
		Portfolio, $100$ nodes & CVaR & 300 & 112 & 31.9 & -- & 81.9 & 211 & 11 & 462 & 5662 & 4148 \\
		\bottomrule
	\end{tabular}}
	\caption{Fixed number of iterations: training time in seconds, LP solves per second of \fsddp{} with four threads in thousands, and peak memory footprint in MB. SDDP.jl runs with four threads and three iterations beyond the limit, MSPPy serially, and the memory of SDDP.jl refers to Gurobi. Medians over the seeds where there are several. On the portfolio case with $1{,}000$ nodes per stage, we stop SDDP.jl and MSPPy when their memory footprint exceeds $14$~GB, which happens within the first $25$ iterations. On Brazil SA100, MSPPy exceeds the $16$~GB of the machine and swaps memory to the disk.}
	\label{tab:app_fixed}
\end{table}

Table~\ref{tab:app_fixed} reports the training times for a fixed number of iterations, in which \fsddp{}, SDDP.jl, and MSPPy solve essentially the same LPs. \fsddp{} is faster for every problem, but the differences are much larger for problems with small LPs, where the overhead per solve dominates, than for large ones, where most of the time is spent inside the LP solver, favoring Gurobi over Clp.

Table~\ref{tab:app_fixed} also illustrates that \fsddp{} needs much less memory. About $0.3$~GB of the footprint of SDDP.jl is taken by Julia and the loaded packages. On Brazil SA100, the footprint of \fsddp{} is $2.7$~GB after one hour, while those of SDDP.jl and MSPPy exceed $14$~GB after about $20$ and $8$ minutes. For the portfolio case, the footprint of \fsddp{} is $7.9$~GB after one hour, while those of SDDP.jl and MSPPy exceed $14$~GB within a few minutes. Four threads reduce the training time of \fsddp{} considerably, close to a linear speedup for the longest runs.

Since a better bound does not necessarily imply a better policy, we also evaluate the policies of all libraries in the Brazilian cases. To this end, we pause the training after a shorter and a longer wall time, simulate the expected cost of the current policy on $2{,}000$ common lattice paths, and then continue the training. We report the gap between this cost and the best optimistic bound that any library attains for the case within the longer wall time. The results of this experiment are presented in Table~\ref{tab:policy}.

\begin{table}[t]
	\centering
	\small
	\begin{tabular}{lrrrrrr}
		\toprule
		& & \fsddp{} & SDDP.jl & SDDP.jl & MSPPy & StOpt \\
		case & minutes & & HiGHS & Gurobi & & \\
		\midrule
		Brazil 24 & 1 & \textbf{0.80}\rlap{$^{***}$} & 1.08 & 0.99 & 1.25 & 1.42 \\
		 & 5 & \textbf{0.65}\rlap{$^{*}$} & 0.74 & 0.71 & 0.84 & 1.53 \\
		\addlinespace
		Brazil 120 & 5 & \textbf{0.93}\rlap{$^{***}$} & 2.78 & 1.93 & 2.87 & 11.52 \\
		 & 20 & \textbf{0.55}\rlap{$^{***}$} & 1.61 & 1.16 & 1.85 & 2.99 \\
		\addlinespace
		Brazil SA100 & 5 & \textbf{3.91}\rlap{$^{***}$} & -- & 6.36 & 8.74 & 32.36 \\
		 & 60 & \textbf{3.01}\rlap{$^{***}$} & -- & -- & -- & 9.45 \\
		\bottomrule
	\end{tabular}
	\caption{Gap of the value of each library's policy in \% after fixed wall times (one run per library). Bold indicates the best policy, stars significance over all other policies in two-sided paired $t$-tests ($5$\% ($^{*}$), $1$\% ($^{**}$), $0.1$\% ($^{***}$)). For StOpt, we report the first iteration that ends after the time limit (up to $112$ seconds delayed). Dashes mark policies that do not exist: SDDP.jl with HiGHS does not run on Brazil SA100, and SDDP.jl with Gurobi and MSPPy are stopped there before $60$ minutes, when their memory footprint exceeds $14$~GB.}
	\label{tab:policy}
\end{table}

The policy of \fsddp{} has the lowest expected cost for all three cases after each wall time. All other policies are significantly worse in two-sided paired $t$-tests at the $5$\% level. On Brazil 120, the policy of \fsddp{} after $5$ minutes is even better than those of all other libraries after $20$ minutes. After one hour on Brazil SA100, the value of the policy of \fsddp{} is still $3.0$\% above its optimistic bound, confirming that this case does not converge within the time limit.

\subsection{Effect of Control Variate on Convergence} \label{sec:cv}
In this section, we compare the convergence check with and without the control variate of Section~\ref{sec:control_variate} on the risk-neutral variants with gap tolerances of $5$\% and $1$\%. Both checks use the level $\gamma = 95$\%, the level $\gamma_f = 99.9$\% of early failure, the relative spacing $g = 0.1$, and a maximum of $100{,}000$ test paths per test. 

Since the tests do not change the training, a single training run per seed serves both checks and tolerances. The time of a check is the training time until its stop plus the time of its own tests. We use ten seeds for the four smaller cases and Brazil 24 and three seeds for Brazil 120 and its version with $1{,}000$ nodes per stage from Appendix~\ref{app:results}. The window of the screen is $w = 20$ for the four smaller cases and $w = 100$ for the Brazilian cases, whose checks stop after hundreds to thousands of iterations. The training ends after five times the iterations of Table~\ref{tab:app_fixed} on the smaller cases and Brazil 24, and on all cases after $8$ hours or when the memory footprint exceeds $14$~GB. We do not run either check with a tolerance of $1$\% on the version with $1{,}000$ nodes, whose memory footprint exceeds $14$~GB long before a gap of $1$\% is within reach. To validate the stops, we evaluate every stopped policy on new lattice paths, which neither the training nor the tests use, adding batches of $2{,}000$ paths until the standard error of its gap is at most $0.05$\% of the optimistic bound. 

\begin{table}[t]
	\centering
	\small
	\begin{tabular}{lrrrrrrr}
		\toprule
		& & \multicolumn{2}{c}{iterations} & \multicolumn{2}{c}{test paths ($10^3$)} & \multicolumn{2}{c}{seconds} \\
		\cmidrule(lr){3-4} \cmidrule(lr){5-6} \cmidrule(lr){7-8}
		case & $\rho$ & classic & CV & classic & CV & classic & CV \\
		\midrule
		\multicolumn{8}{l}{gap tolerance $5$\%} \\
		\addlinespace
		Inventory & 4.49e-10 & 29 & 28 & 1 & 1 & 0.1 & 0.1 \\
		Gas storage & 1.89e-4 & 50 & 28 & 8 & 1 & 0.4 & 0.1 \\
		Battery & 6.82e-4 & 42 & 28 & 2 & 1 & 0.2 & 0.1 \\
		Aggregate planning & 4.73e-4 & 50 & 24 & 8 & 1 & 0.5 & 0.1 \\
		Brazil 24 & 1.08e-2 & 396 & 311 & 30 & 3 & 17.3 & 4.2 \\
		Brazil 120 & 1.44e-2 & 1{,}747 & 1{,}312 & 23 & 6 & 361 & 194 \\
		Brazil 120, $J = 1{,}000$ & 1.20e-2 & 3{,}318 & 1{,}760 & 33 & 6 & 17{,}190 & 5{,}483 \\
		\midrule
		\multicolumn{8}{l}{gap tolerance $1$\%} \\
		\addlinespace
		Inventory & 2.68e-26 & 46 & 32 & 2 & 1 & 0.2 & 0.1 \\
		Gas storage & 5.45e-5 & 50 & 40 & 100 & 1 & 3.7 & 0.2 \\
		Battery & 5.75e-4 & 50 & 31 & 32 & 1 & 1.1 & 0.1 \\
		Aggregate planning & 3.51e-4 & 50 & 32 & 100 & 1 & 4.1 & 0.2 \\
		Brazil 24 & 3.79e-3 & 2{,}746 & 2{,}156 & 722 & 35 & 1{,}383 & 138 \\
		Brazil 120 & 9.65e-3 & 10{,}219 & 12{,}872 & 478 & 32 & 13{,}065 & 10{,}305 \\
		\bottomrule
	\end{tabular}
	\caption{Convergence check without (classic) and with the control variate (CV), both with four threads: iterations until the stop, test paths simulated by the tests until the stop in thousands, seconds of the training until the stop and of the tests, and the variance ratio $\rho$ of the control variate at the stop. Medians over the seeds. The classic check with a tolerance of $1$\% reaches the iteration limit of $3{,}000$ on Brazil 24 in four of the ten runs, and one run of the classic check for $J = 1{,}000$ ends when its memory footprint exceeds $14$~GB. We include the values of these runs at their limits. We do not run either check with a tolerance of $1$\% for $J = 1{,}000$.}
	\label{tab:cv}
\end{table}

The results of the experiment are summarized in Table~\ref{tab:cv} and show that the control variate reduces the variance of profits by factors $1/\rho$ of about $1{,}500$ to $18{,}000$ in the gas storage, battery, and aggregate planning cases, to numerical zero in the inventory case, and by factors of $69$ to $264$ in the Brazilian cases. This saves time in two ways. First, the screen and the tests pass earlier, so the check stops after fewer iterations in most cases. Second, every test requires fewer paths for a given precision. For the four smaller cases, the check with the control variate stops after medians of $24$ to $40$ iterations, and in $77$ of the $80$ runs, the first test passes with $1{,}000$ paths. The classic check stops after medians of $29$ to $50$ iterations, but its tests need up to $8{,}000$ paths with a tolerance of $5$\% and, on the gas storage and aggregate planning cases, the maximum of $100{,}000$ paths with a tolerance of $1$\%. Hence, with a tolerance of $1$\%, the classic check takes $1.1$ to $4.1$ seconds on the gas storage, battery, and aggregate planning cases, compared to $0.1$ to $0.2$ seconds with the control variate.

For the Brazilian cases, both effects add up. For Brazil 24, the classic test requires more iterations, more test paths, and significantly more time for completion. Also, with a tolerance of $1$\%, the classic check stops in only $6$ of the $10$ runs within the limit of $3{,}000$ iterations. With the control variate, the checks stop in all ten runs after a median of $2{,}156$ iterations and $138$ seconds. 

For Brazil 120 and its version with $1{,}000$ nodes, the training dominates the time with a tolerance of $5$\%. Still, the control variate reduces the iterations by factors of $1.3$ and $1.9$, the test paths by factors of $3.8$ and $5.5$, and the overall time by factors of $1.9$ and $3.1$. With a tolerance of $1$\%, both checks certify the policy of Brazil 120 in all three runs. This is the only case in Table~\ref{tab:cv} in which the classic check stops after fewer iterations, $10{,}219$ instead of $12{,}872$, since all its tests use the level $\gamma$, while the levels \eqref{eq:spending} of the tests with the control variate increase with their number. Nevertheless, the check with the control variate stops earlier, after $2.9$ instead of $3.6$ hours, since it needs $32{,}000$ instead of $478{,}000$ test paths. To the best of our knowledge, a gap of $1$\% has not been certified for a lattice version of the Brazilian case with $120$ stages before. For comparison, \citet{ShapiroTekayaDaCostaSoares2013} report a gap of $22$\% after $3{,}000$ iterations and about $38$ hours for a sample average approximation of the case.

On the new paths, $212$ of the $213$ stopped policies are within the tolerance, with maxima of $4.90$\% for a tolerance of $5$\% and $0.99$\% for $1$\%. The exception is one of the three runs of the classic check on Brazil 120 with a tolerance of $1$\%, which stops at a policy with a gap of $1.09$\% on the new paths, $2.1$ standard errors above the tolerance. This is an error of the first kind, which the level $\gamma = 95$\% permits. 

\section{Conclusion} \label{sec:conclusion}
In this paper, we present \fsddp{}, an open-source library for linear multi-stage stochastic programs with Markovian uncertainty represented by scenario lattices. The library is available on GitHub and PyPI under the MIT license, allowing other researchers to use it as a basis for their own research and extend it with their methods. Since the free LP solver Clp is included, \fsddp{} requires no separate solver installation or commercial license and works out of the box in Python. Its modeling language allows users to define Markovian problems in a few lines of code, while \fsddp{} builds the scenario lattice and handles the decomposition.

Our benchmarks show that \fsddp{} is the fastest of the compared libraries on every test problem. It reaches a bound within $0.1$\% of the converged value $7.0$ to $96.5$ times faster than SDDP.jl, $9.6$ to $49.1$ times faster than StOpt, and on a single thread, $4.5$ to $9.7$ times faster than MSPPy. On large problems, it attains bounds within minutes that other libraries do not reach within $20$ or $60$ minutes. Additionally, on the Brazilian cases, its policies have significantly lower expected costs than those of all other libraries after the same wall time. The control variate reduces the number of test paths of the convergence check by up to two orders of magnitude, and with it, \fsddp{} certifies a gap of $1$\% on Brazil 120 within about three hours. Finally, \fsddp{} needs considerably less memory than SDDP.jl and MSPPy.

Future research will extend \fsddp{} in three directions. Firstly, we plan to support nonlinear stage problems. Secondly, we plan to integrate Gurobi as an alternative solver for large-scale problems where the speed of the solver dominates computation time. Thirdly, we plan to support binary decision variables in the stage problems.

\bibliographystyle{plainnat}
\bibliography{refs}

\newpage
\appendix

\section{Additional Results} \label{app:results}
This appendix investigates how the training time of \fsddp{} increases with the number of nodes per stage and decreases with the number of threads. We use the problem Brazil 120 for this experiment and compare \fsddp{} with SDDP.jl.

Table~\ref{tab:app_scaling} shows that the time per iteration of \fsddp{} grows at most linearly in the number of nodes per stage, from $0.022$~seconds with $10$ nodes to $0.60$~seconds with $500$ nodes, and $1.2$~seconds with $1{,}000$ nodes. In contrast, the time per iteration of SDDP.jl with Gurobi grows faster than linearly. Therefore, with $1{,}000$ nodes, it does not complete a single iteration within $45$ minutes. At this size, the memory footprint of SDDP.jl increases to about $60$~GB, far beyond the $16$~GB of the machine, while that of \fsddp{} is $6.9$~GB after one hour. Four threads reduce the training time by factors of $2.4$ to $3.1$.

\begin{table}[t]
	\centering
	\small
	\begin{tabular}{rrr}
		\toprule
		$J$ & \fsddp{} & SDDP.jl Gurobi \\
		\midrule
		10 & 0.022 & 0.065 \\
		20 & 0.034 & -- \\
		50 & 0.070 & 0.34 \\
		100 & 0.130 & -- \\
		200 & 0.248 & 2.47 \\
		500 & 0.604 & -- \\
		1{,}000 & 1.19 & $> 2{,}700$ \\
		\bottomrule
	\end{tabular}
	\hspace{1cm}
	\begin{tabular}{lrr}
		\toprule
		& \multicolumn{2}{c}{threads} \\
		\cmidrule(lr){2-3}
		case & 2 & 4 \\
		\midrule
		Gas storage & 1.54 & 2.37 \\
		Brazil 24 & 1.77 & 2.87 \\
		Brazil 120 & 1.81 & 3.10 \\
		\bottomrule
	\end{tabular}
	\caption{Scaling of \fsddp{}. Left: seconds per iteration on Brazil 120 (risk neutral) with $J$ nodes per stage and four threads, averaged over $100$ iterations of \fsddp{} and $53$ iterations of SDDP.jl with Gurobi, which favors SDDP.jl, since iterations become more expensive as cuts accumulate. With $1{,}000$ nodes, SDDP.jl completes no iteration within $45$ minutes. Right: speed-up of the training for the fixed number of iterations over one thread.}
	\label{tab:app_scaling}
\end{table}

\section{Ablation Study} \label{app:ablation}
To assess the design choices of Section~\ref{sec:design}, we switch them off one at a time and train \fsddp{} with three seeds on the risk-neutral variants of gas storage, aggregate planning, and both Brazilian cases. Table~\ref{tab:ablation} reports the time until the bound is within $0.1$\% of the common value of the final bounds relative to the default settings and, for the Brazilian cases, the change of the bound after the training time of the default settings.

None of the choices concerning the stage LPs is worth switching off, and their effect is largest on Brazil 120, which has the largest stage problems. The most important of these is the small preallocated block of cut rows, since $256$ instead of $32$ initial rows slows down the training by a factor of up to $2.8$. Cut selection matters most for long runs. Without it, the bound of Brazil 120 after the training time with the default settings is $2.7$\% lower. The dominance and activity rules are not faster than Level~1 dominance for any case. Experience replay with a batch of $50$ points every $20$ iterations speeds up gas storage and Brazil 120, but not aggregate planning and Brazil 24. Finally, shared cut pools, which apply only to the stagewise independent inventory case, save $9$\% there.

\begin{table}[t]
	\centering
	\small
	\begin{tabular}{lrrrr}
		\toprule
		& \multicolumn{2}{c}{time relative to default} & \multicolumn{2}{c}{change of bound (\%)} \\
		\cmidrule(lr){2-3} \cmidrule(lr){4-5}
		setting & gas & aggregate & Brazil 24 & Brazil 120 \\
		\midrule
		per-node bases off & 1.10 & 1.16 & $-0.43$ & $-1.02$ \\
		steepest edge pricing & 1.05 & 1.04 & $-0.23$ & $-0.70$ \\
		Clp scaling on & 0.98 & 1.19 & $-0.57$ & $-1.45$ \\
		no cut row scaling & 0.99 & 1.00 & $-0.47$ & $-1.03$ \\
		256 initial cut rows & 2.80 & 2.72 & $-0.25$ & $-3.54$ \\
		\addlinespace
		no cut selection & 1.06 & 1.00 & $-0.64$ & $-2.65$ \\
		dominance instead of Level~1 & 1.07 & 1.26 & $-0.19$ & $-0.25$ \\
		activity instead of Level~1 & 1.11 & 1.01 & $-0.35$ & $-0.66$ \\
		\addlinespace
		experience replay & 0.64 & 1.02 & $-0.25$ & $+3.79$ \\
		\bottomrule
	\end{tabular}
	\caption{Effect of switching off one design choice at a time, risk-neutral variants, four threads, medians over three seeds. Gas storage and aggregate planning: time until the bound is within $0.1$\% of the common value of the final bounds, relative to the default settings. Brazilian cases: change of the bound in \% after the training time of the default settings.}
	\label{tab:ablation}
\end{table}

\end{document}